\documentclass[letterpaper,11pt]{article} 

\usepackage{opticameet3} 

\newcommand\authormark[1]{\textsuperscript{#1}}

\usepackage{amsmath,amssymb}
\usepackage[colorlinks=true,bookmarks=false,citecolor=blue,urlcolor=blue]{hyperref} 
\usepackage[utf8]{inputenc}
\usepackage{amsthm} 
\usepackage{amssymb} 
\numberwithin{equation}{section}
\usepackage{titlesec}
\titleformat{\section}
{\bfseries\Large}
{\thesection}
{1em}
{}
\titleformat{\subsection}
{\bfseries\large}
{\thesubsection}
{1em}
{}

\newtheorem{theorem}{Theorem}[section]   
\newtheorem{lemma}{Lemma}[section]       
\newtheorem{definition}{Definition}[section] 
\newtheorem{proposition}{Proposition}[section]

\newtheorem{remark}{Remark}[section]
\newtheorem{example}{Example}[section]
\newtheorem*{proof*}{Proof}

\makeatletter
\g@addto@macro\normalsize{%
	\setlength{\abovedisplayskip}{4pt}%
	\setlength{\belowdisplayskip}{4pt}%
	\setlength{\abovedisplayshortskip}{4pt}%
	\setlength{\belowdisplayshortskip}{4pt}%
}
\makeatother

\usepackage{graphicx}
\usepackage{amsmath}
\usepackage[version=4]{mhchem}
\usepackage{siunitx}
\usepackage{longtable,tabularx}
\usepackage{enumitem}
\usepackage[utf8]{inputenc}
\usepackage{xcolor} 
\usepackage{float}

\renewcommand{\u}{\mathbf{u}} 
 
\renewcommand{\v}{\mathbf{v}}

\renewcommand{\v}{\mathbf{v}}
\newcommand{\R}{\mathbb{R}}

\numberwithin{equation}{section}
\numberwithin{lemma}{section}
\numberwithin{definition}{section}

\begin{document}
	
	\title{Continuous-Time Dynamics for Strongly Pseudomonotone Variational Inequalities and Monotone Inclusions with Stochastic Perturbations}
	
	
	\author{Niran Meher\authormark{1}, \quad Akash Ashirbad Panda\authormark{2}, \quad Sabyasachi Pani\authormark{3} 
	}
	
	\address{\authormark{1, 2, 3}Department of Mathematics, School of Basic Sciences, Indian Institute of Technology Bhubaneswar, Odisha-752050, India
	}
	
	\email{\authormark{1}a23ma09011@iitbbs.ac.in, \ \authormark{2}akashpanda@iitbbs.ac.in, \ 
		\authormark{3}spani@iitbbs.ac.in} 
	

	\begin{abstract}
		This paper investigates stochastic continuous-time dynamical systems for solving variational inequality and monotone inclusion problems in finite-dimensional Hilbert spaces. We first study a stochastic projected dynamical system driven by Brownian motion for variational inequalities under random perturbations. Assuming that the governing operator is strongly pseudomonotone and Lipschitz continuous, we establish existence and uniqueness of global strong solutions, almost sure convergence of trajectories to the unique solution, and explicit convergence rates in expectation under both bounded and vanishing noise regimes. In addition, we show that the associated projection residuals decay asymptotically, providing a quantitative measure of trajectory stability.
		\vspace{-0.5cm}
		\paragraph{}
		We then consider monotone inclusion problems involving the sum of a maximal monotone operator and a monotone Lipschitz continuous operator whose sum is strongly monotone. For this class, we analyze the corresponding stochastic forward–backward dynamical system. By combining resolvent-based Lyapunov techniques with stochastic analysis, we prove global well-posedness, almost sure convergence, and exponential convergence in expectation, thereby extending classical deterministic forward–backward flows to stochastic settings. The proposed framework covers constrained optimization with strongly pseudoconvex objectives and composite optimization problems with strongly convex structure. Numerical experiments for both linear and nonlinear models, under various noise configurations, corroborate the theoretical convergence results.

	\end{abstract}
	
	\vspace{0.5cm}
	
    \vspace{0.2cm}


		\section{Introduction}
		
		Variational inequalities, and more generally monotone inclusion problems, constitute a fundamental class of problems in nonlinear analysis and appear across diverse applications, including optimization theory, partial differential equations, machine learning, game theory, network models, economics, and finance; see, for instance, \cite{Kinderlehrer2000, bookfrancisco, bookcombettes, bookboyd2004} and the references cited therein.
		
		In this work, we first consider the following finite-dimensional variational inequality:
		\begin{equation} \tag{VI(F, K)} \label{eq:vi}
			\text{Find } x \in K \text{ such that } 
			\langle F(x),\, y - x \rangle \ge 0, 
			\quad \text{for all } y \in K,
		\end{equation}
		where \(K \subset \mathbb{R}^d\) is a nonempty, closed, and convex set, and the operator
		\(F : K \to \mathbb{R}^d\) is assumed to be \(\mu\)-strongly pseudomonotone and \(L\)-Lipschitz continuous. We denote by \(\mathcal{S}\) the solution set of~\eqref{eq:vi}.
		
		Over the past decades, continuous-time dynamical systems have emerged as a powerful analytical framework for the study of variational inequalities, optimization problems, and monotone inclusions; see, for example, \cite{bruck1975, antipin1994, bolte2003, ha2018, hu2006, pappalardo2002, xia2002, bot2018, bot2020, xia2000, adly2025, attouch2011, attouch2025}. In this context, Ha et al.~\cite{ha2018} investigated the projected dynamical system associated with the projection operator \(P_K\) onto the set \(K\),
		\begin{equation}\label{eq:pds} \tag{PDS}
			\left\{
			\begin{aligned}
				\dot{x}(t) &= 
				P_K\bigl(x(t) - \lambda F(x(t))\bigr) - x(t), \qquad t>0, \\[3pt]
				x(0) &= x_0 , 
			\end{aligned}
			\right.
		\end{equation}
		and proved that the trajectory of~\eqref{eq:pds} converges exponentially to the solution of~\eqref{eq:vi}, provided that
		\(\lambda \in \left( 0, \tfrac{2\mu}{L^2} \right)\).
		The dynamics~\eqref{eq:pds} can thus be viewed as continuous-time analogues of classical projection-type algorithms for variational inequalities; see, e.g., \cite{bookfrancisco, solodov1999}.
		
		Despite these advances, many contemporary applications involve operators that are subject to uncertainty or can only be accessed through noisy observations or sampling. In such settings, the operator \(F\) often admits a stochastic representation of the form
		\[
		F(x) := \mathbb{E}\big[\, f(x,\xi) \,\big],
		\]
		where \(\xi\) is an \(m\)-dimensional random vector defined on a probability space \((\Omega,\mathcal{F},\mathbb{P})\), and, for each realization of \(\xi\), the mapping \(f(\cdot,\xi):\mathbb{R}^d \to \mathbb{R}^d\) is continuous. This formulation naturally arises in a variety of contexts, including machine learning~\cite{bottou2018, booksra}, game theory~\cite{ravat2011}, and Nash equilibrium problems~\cite{franci2022}. In many practical situations, the exact evaluation of \(F(x)\) is infeasible. Even when the distribution of \(\xi\) is known, computing the expectation \(\mathbb{E}[f(x,\xi)]\) typically requires high-dimensional integration and can be computationally prohibitive. In other cases, the distribution of \(\xi\) itself is unknown, and information about \(\xi\) is available only through empirical data or sampling procedures. Moreover, the mapping \(f(x,\xi)\) may not be directly accessible and must instead be approximated via stochastic simulation.
		
		In such environments, deterministic projected dynamical systems are no longer adequate for modeling the underlying dynamics, and the variational inequality~\eqref{eq:vi} must be studied under stochastic perturbations. This consideration motivates the introduction of a stochastic counterpart of~\eqref{eq:pds}, namely the stochastic projected dynamical system
		\begin{equation} \tag{SPDS} \label{eq:spds}
			\left\{
			\begin{aligned}
				dX(t)
				&= \bigl( P_K(X(t) - \lambda F(X(t))) - X(t) \bigr)\, dt
				+ \Phi(t,X(t))\, dW(t), \quad t>0, \\[4pt]
				X(0) &= X_{0},
			\end{aligned}
			\right.
		\end{equation}
		defined on a complete filtered probability space 
		\((\Omega, \mathcal{F}, (\mathcal{F}_t)_{t \ge 0}, \mathbb{P})\). Here,
		\(\Phi : \mathbb{R}_+ \times \mathbb{R}^d \to \mathbb{R}^{d \times m}\) denotes a measurable diffusion matrix, and \(W(t)\) is an \((\mathcal{F}_t)_{t \ge 0}\)-adapted \(m\)-dimensional Brownian motion. The resulting process \(X(\cdot)\) is an It\^o diffusion driven by the same Brownian motion \(W\), reflecting both the projected dynamics induced by \(F\) and the stochastic perturbations modeled through \(\Phi\).
        
		\medskip
		We next extend the variational inequality~\eqref{eq:vi} to the more general monotone inclusion problem
		\begin{equation} \tag{MI} \label{eq:MI}
			\text{Find } x \in \mathbb{R}^d \text{ such that } 
			0 \in F(x) + A(x),
		\end{equation}
		under the structural assumptions
		\begin{equation} \tag{\(H_1\)} \label{ass:H1}
			\left\{
			\begin{aligned}
				&F : \mathbb{R}^d \to \mathbb{R}^d \ \text{is monotone and } L\text{-Lipschitz continuous}, \\
				&A : \mathbb{R}^d \rightrightarrows \mathbb{R}^d \ \text{is maximal monotone}, \\
				&F + A \ \text{is } \mu\text{-strongly monotone}.
			\end{aligned}
			\right.
		\end{equation}
		The monotone inclusion framework encompasses a wide range of models arising in nonlinear analysis and optimization, including constrained minimization, saddle-point formulations, and regularized composite optimization problems; see, for instance, \cite{bookcombettes, maulen-soto2024, bot2018, vuong2021}.
		
		Within this setting, Boţ and Csetnek~\cite{bot2018} investigated the forward–backward dynamical system

     \begin{equation}\label{eq:FBDS} \tag{FBDS}
     \left\{
    \begin{aligned}
    \dot{x}(t) &= 
    J_{\lambda A}\bigl(x(t) - \lambda F(x(t))\bigr) - x(t), \qquad t>0, \\[3pt]
    x(0) &= x_0 ,
    \end{aligned}
    \right.
    \end{equation}
    and established exponential convergence of its trajectories to the unique solution of~\eqref{eq:MI}. Here, \(J_{\lambda A} = (I + \lambda A)^{-1}\) denotes the resolvent of the maximal monotone operator \(A\), corresponding to a backward (implicit) step, while the term \(x(t) - \lambda F(x(t))\) represents a forward (explicit) step. These are fundamental in monotone operator theory; see~\cite{bookcombettes} for further background.

		When evaluations of the operator \(F\) are affected by stochastic noise, a natural extension of~\eqref{eq:FBDS} is provided by the stochastic forward–backward dynamical system
		\begin{equation}\label{eq:SFBDS} \tag{SFBDS}
			\left\{
			\begin{aligned}
				dX(t) &= \bigl( J_{\lambda A}(X(t) - \lambda F(X(t))) - X(t) \bigr)\,dt
				+ \Phi(t, X(t))\, dW(t), \qquad t>0, \\[4pt]
				x(0) &= X_0 .
			\end{aligned}
			\right.
		\end{equation}
		System~\eqref{eq:SFBDS} extends the deterministic forward–backward dynamics~\eqref{eq:FBDS} to stochastic environments and captures the effect of random perturbations arising from noisy operator evaluations.

        Both the variational inequality problem~\eqref{eq:vi} and the monotone inclusion problem~\eqref{eq:MI}, together with their associated stochastic dynamical systems, admit natural interpretations within optimization theory. In the variational inequality framework, choosing \(F = \nabla h\) in~\eqref{eq:vi} yields the constrained optimization problem
\begin{equation}\label{eq:constr-opt} \tag{OP1}
	\min_{x \in K} h(x),
\end{equation}
where \(h : \mathbb{R}^d \to \mathbb{R}\) is a strongly pseudoconvex function, which may be nonconvex.

In the monotone inclusion setting, taking \(F = \nabla h\) and \(A = \partial g\), where \(\partial g\) denotes the convex subdifferential of \(g\),
\[
\partial g(x)
:= \bigl\{ v \in \mathbb{R}^d : 
\langle v, y - x \rangle + g(x) \le g(y),
\quad  \text{for all } y \in \mathbb{R}^d \bigr\},
\]
leads to the composite optimization problem
\begin{equation}\label{eq:composite-opt} \tag{OP2}
	\min_{x \in \mathbb{R}^d} \, h(x) + g(x),
\end{equation}
where \(h\) is convex and differentiable with \(L\)-Lipschitz continuous gradient, and \(g\) is a proper, lower semicontinuous, and convex function that may be nonsmooth; see, for example, \cite{bookcombettes, bot2018, vuong2021}. A concrete application of this framework to sparse signal recovery via \(\ell^{1}\)-regularization is presented in Example~\ref{ex:l1-signal}. If the sum \(h+g\) is \(\mu\)-strongly convex, then the operator \(\nabla h + \partial g\) is \(\mu\)-strongly monotone. In this case, the stochastic resolvent system~\eqref{eq:SFBDS} can be interpreted as a continuous-time analogue of stochastic proximal–gradient (forward–backward) methods.

The objective of this work is to establish the existence and uniqueness of solutions to the stochastic systems~\eqref{eq:spds} and~\eqref{eq:SFBDS}, and to analyze their long-term behavior in order to solve~\eqref{eq:vi} and~\eqref{eq:MI} when the underlying operators cannot be evaluated exactly or are subject to stochastic perturbations. In particular, we aim to identify conditions under which the trajectories of these systems converge almost surely and in expectation to the solution of the corresponding variational inequality or monotone inclusion, and to characterize the noise regimes for which such convergence is guaranteed.

		\subsection{Related Work}
		Early developments on continuous-time dynamical systems were motivated by unconstrained convex minimization, beginning with the gradient flow studied by 
		Bruck~\cite{bruck1975},
		\begin{equation} \tag{GF} \label{eq:GF}
			\left\{
			\begin{aligned}
				\dot{x}(t) + \nabla h(x(t)) = 0, \qquad t>0, \\[3pt]
				x(0) = x_{0}, \hspace{3.20cm}
			\end{aligned}
			\right.
		\end{equation}
		for which the trajectory \(x(t)\) converges to a minimizer of \(h\) under standard convexity and smoothness assumptions. More precisely, when \(h\) is convex, differentiable, and has an \(L\)-Lipschitz continuous gradient, then \(x(t)\to\arg\min h\) and 	\(h(x(t))\to\min h\) with rate \(\mathrm{o}\left(\frac{1}{t}\right)\) as \(t\to+\infty\).

		Subsequently, Antipin~\cite{antipin1994} and Bolte~\cite{bolte2003} extended this  continuous-time viewpoint to constrained convex minimization—equivalently, to variational inequalities with \(F=\nabla h\)—by analyzing the projected gradient flow
		\begin{equation}\tag{PGDS} \label{eq:Proj grad dyna}
			\left\{
			\begin{aligned}
				\dot{x}(t) + x(t) = P_K\bigl(x(t) - \lambda\nabla h(x(t))\bigr), \qquad t>0, \\[3pt]
				x(0) = x_{0}. \hspace{5.5cm}
			\end{aligned}
			\right.
		\end{equation}
		Building on this line of work, Xia, Leung, and Wang~\cite{xia2002} investigated the 
		general projected dynamical system \eqref{eq:pds}
		and established asymptotic stability when \(F\) is monotone and \(L\)-Lipschitz with  \(0<\lambda<1/L\). Pappalardo and Passacantando~\cite{pappalardo2002} later established global exponential stability under the stronger assumption that \(F\) is \(\mu\)-strongly monotone with \(0<\lambda<2\mu/L^{2}\). More recently, Ha et al.~\cite{ha2018} extended these results to the broader class of strongly pseudomonotone operators. Their analysis is based on an appropriate Lyapunov function technique, which shows that the trajectories \(x(t)\) of \eqref{eq:pds} converge to the solution of \eqref{eq:vi}.
		
		A related forward–backward type system was also investigated by Abbas and Attouch 
		in~\cite{abbas2015}, where the evolution
		\begin{equation}\tag{ProxDS}\label{eq:ProxDS}
			\left\{
			\begin{aligned}
				\dot{x}(t) + x(t)
				&= \operatorname{prox}_{\lambda g}\!\bigl(x(t) - \lambda F(x(t))\bigr),
				\qquad t>0, \\[3pt]
				x(0) &= x_{0}.
			\end{aligned}
			\right.
		\end{equation}
		was studied in connection with finding zeros of the operator sum \(\partial g + F\), 
		a particular instance of the inclusion problem~\eqref{eq:MI}.  
		Here \(g : \mathbb{R}^d \to \mathbb{R}\cup\{+\infty\}\) is a proper, convex, and lower semicontinuous function,  
		\(F : \mathbb{R}^d \to \mathbb{R}^d\) is a cocoercive operator, and \(\partial g\) denotes the convex  subdifferential of \(g\). The mapping \(\operatorname{prox}_{\lambda g} := (I + \lambda\,\partial g)^{-1}\) is the proximal operator associated with \(\lambda g\). Their results establish the convergence of the trajectories \(x(t)\) of the dynamical system \eqref{eq:ProxDS} to a solution of \eqref{eq:MI} under the classical assumptions of monotonicity and cocoercivity.
		
		The deterministic forward–backward dynamics associated with~\eqref{eq:MI} have been extensively studied. Several works (see, for example, \cite{bookcombettes, bot2018, abbas2015, vuong2021}) analyze continuous-time systems of the form~\eqref{eq:FBDS} in the absence of noise. In particular, Boţ and Csetnek~\cite{bot2018} established exponential convergence of the 
		trajectories of~\eqref{eq:FBDS} to the solution of~\eqref{eq:MI} whenever \(F\) is monotone, \(L\)-Lipschitz and \(A\) is maximal monotone such that their sum is strongly monotone. Moreover, time discretization of~\eqref{eq:FBDS} yields the relaxed forward–backward algorithm~\cite{attouch2019, vuong2021}, a fundamental tool for solving monotone inclusion problems and composite convex minimization.

		Despite these advances, all the works discussed above remain confined to deterministic settings. To the best of our knowledge, there are no continuous-time dynamical systems results that address situations in which the operator \(F\) in \eqref{eq:vi}—or the gradient \(\nabla h\) in the constrained problem \eqref{eq:constr-opt}—is perturbed by noise or stochastic uncertainty. A recent contribution in this direction is due to Maulén-Soto, Fadili, and Attouch~\cite{maulen-soto2024}, who investigated the stochastic gradient flow
		\begin{equation} \tag{SGF} \label{eq:sgf}
			\left\{
			\begin{aligned}
				dX(t)
				&= -\nabla h(X(t))\,dt + \Phi(t,X(t))\,dW(t), \qquad t>0, \\[3pt]
				X(0) &= X_{0},
			\end{aligned}
			\right.
		\end{equation}
		which serves as the stochastic counterpart of~\eqref{eq:GF} in the unconstrained convex setting where \(h\) is differentiable and \(\nabla h\) is \(L\)-Lipschitz continuous,  \( \Phi : \mathbb{R}_+ \times \mathbb{R}^d \to \mathbb{R}^{d \times m} \) is a measurable matrix-valued function that governs the noise intensity, and \( W(t) \) is an \( m \)-dimensional Brownian motion defined on a complete filtered probability space \((\Omega, \mathcal{F}, (\mathcal{F}_t)_{t \ge 0}, \mathbb{P})\). Their convergence analysis relies on the diffusion regularity condition
		\begin{equation} \tag{\(H_2\)} \label{ass:H2}
			\left\{
			\begin{aligned}
				&\text{There exists } C_\Phi > 0 \text{ such that }
				\|\Phi(t,x_1) - \Phi(t,x_2)\|_{\mathrm{FB}}
				\le C_\Phi \|x_1 - x_2\|,
				\quad \text{for all } t \ge 0,\; x_1,x_2 \in \mathbb{R}^{d}, \\[4pt]
				&\Phi_\infty(t) := \sup_{x \in \mathbb{R}^{d}} 
				\|\Phi(t,x)\|_{\mathrm{FB}}
				\le \mathfrak{C},
				\quad \text{for all } t \ge 0 ,
			\end{aligned}
			\right.
		\end{equation}
		where \(\|\cdot\|_{\mathrm{FB}}\) denotes the Frobenius norm.  
		Under Assumption~\eqref{ass:H2}, they established expectation bounds of order  	\(\mathcal{O}\!\left(\frac{1}{t}\right) + \mathcal{O}(\mathfrak{C}^{2})\) for the ergodic quantities
		\[
		h\!\left( \frac{1}{t}\int_{0}^{t} X(s)\, ds \right) - \min h,
		\qquad
		\frac{1}{t}\int_{0}^{t} h(X(s))\, ds - \min h,
		\]
		and proved the almost surely convergence of \(X(t)\) to a minimizer of \(h\), while  
		\(h(X(t)) \to \min h\) as \(t \to \infty\), provided in addition that \(\Phi_{\infty}(t)\) is square integrable. Both ergodic quantities were shown to decay at the classical
        \(\mathcal{O}\!\left(\frac{1}{t}\right)\) rate, which coincides with the convergence behavior of the deterministic gradient flow~\eqref{eq:GF}.

		\subsection{Gaps in the Literature and Our Contributions}
		Beyond unconstrained convex minimization, Maulén-Soto, Fadili, and Attouch~\cite{maulen-soto2024} analyzed the stochastic forward–backward dynamical system~\eqref{eq:SFBDS} and established almost sure convergence to solutions of the monotone inclusion problem~\eqref{eq:MI} under the assumptions that $F$ is monotone and cocoercive and that $A$ is maximal monotone. These hypotheses are substantially stronger than the monotone–Lipschitz and maximal-monotone framework adopted for~\eqref{eq:MI} in the present work. In particular, the assumptions imposed here on the variational inequality problem~\eqref{eq:vi}, where $F$ is assumed to be strongly pseudomonotone and Lipschitz continuous, fall outside the monotone–cocoercive setting of~\cite{maulen-soto2024}. Conversely, the framework of~\cite{maulen-soto2024} does not cover the class of variational inequality problems considered in this paper; see Examples~\ref{ex:spds} and~\ref{ex:SFBDS} in Section~\ref{sec:simulation}, as well as the discussion on generalized monotonicity in Karamardian~\cite{karamaradian1990}.
		
		This discrepancy naturally raises the question of whether stochastic stability and convergence properties persist under these weaker and structurally different assumptions on $F$, especially for variational inequality and monotone inclusion problems arising in applications such as machine learning, game theory, and image processing.
		
		Although several subsequent works have investigated stochastic dynamical systems for nonsmooth convex optimization and monotone equations~\cite{maulen-soto2024, maulen-soto2025, mertikopoulos2018, bot2025}, none address stochastic dynamics for strongly pseudomonotone variational inequalities~\eqref{eq:vi}, nor the monotone–Lipschitz plus maximal-monotone setting whose sum is strongly monotone in~\eqref{eq:MI}. This gap motivates the present analysis of the stochastic projected dynamical system~\eqref{eq:spds} and the stochastic forward–backward flow~\eqref{eq:SFBDS} for the two problem classes studied in this work.

		In the present work, we show that stability properties analogous to those enjoyed by 	their deterministic counterparts extend to the stochastic setting. Under Assumption~\eqref{ass:H2}, we establish exponential convergence in expectation for the stochastic projected dynamical system~\eqref{eq:spds}. In addition, assuming 	\(\Phi_{\infty}(t)\) is square-integrable, we obtain almost sure convergence of its trajectories to the unique solution of~\eqref{eq:vi}. In the second part of the work, we turn to the general monotone inclusion framework and analyze the stochastic forward-backward system~\eqref{eq:SFBDS} associated with~\eqref{eq:MI}. The convergence analysis developed in this paper is the stochastic generalizations of the deterministic forward-backward flow~\eqref{eq:FBDS} and its continuous-time stability properties.
		
		The main contributions of this work can be summarized as follows:
		\begin{itemize}
			\item \textbf{Stochastic projected dynamical system for variational inequalities.} We first study the stochastic projected dynamical system~\eqref{eq:spds} associated with the strongly pseudomonotone variational inequality~\eqref{eq:vi}. Under Assumption~\eqref{ass:H2}, we establish existence and uniqueness of strong solutions (see Theorem~\ref{thm:EU-SPDS}). Moreover, Theorem~\ref{thm:expspds} provides exponential convergence in expectation, while Theorem~\ref{theorem:4.0.2} establishes almost sure convergence of the trajectories to the unique solution of~\eqref{eq:vi} under a square-integrability condition on the diffusion term. As a consequence, our results extend the deterministic analysis of Ha~\cite{ha2018} to a stochastic setting.
			\item \textbf{Stochastic forward-backward dynamics for monotone inclusions.} We next consider the monotone inclusion problem~\eqref{eq:MI} and analyze the stochastic dynamical system~\eqref{eq:SFBDS}. In Theorems~\ref{thm:EU} and~\ref{thm:AS-conv}, we establish existence and uniqueness of a global strong solution \(X(t)\), together with almost sure convergence of \(X(t)\) to the unique solution of~\eqref{eq:MI} under Assumption~\eqref{ass:H1}. Furthermore, Theorem~\ref{thm:expSFBDS} provides exponential convergence in expectation, yielding a stochastic extension of the classical deterministic forward-backward system studied by Boţ and Csetnek in~\cite{bot2018}.
			\item \textbf{Applications to constrained and composite optimization.} The general results are specialized to constrained minimization problems \eqref{eq:constr-opt}, where the objective function \(h\) is strongly pseudoconvex, a class that includes nonconvex function. We also consider the composite optimization problem~\eqref{eq:composite-opt}, where \(h\) is convex and differentiable, \(g\) is convex and possibly nonsmooth, and the sum \(h+g\) is strongly convex. In both cases, we discuss the stability and convergence properties of the corresponding stochastic dynamical systems~\eqref{eq:spgs} and~\eqref{eq:sproxgds} (see Section~\ref{sec:application}).
			\item \textbf{Numerical illustrations.}
We complement the theoretical analysis with numerical simulations illustrating the trajectory convergence of the stochastic projected system \eqref{eq:spds} for a representative variational inequality under both time-dependent and time-state-dependent diffusion noise, as illustrated in Figure~\ref{fig:spds-f1}, which shows that the trajectories of \eqref{eq:spds} converge to the solution of \eqref{eq:vi} in the case of time-dependent noise, thereby supporting Theorem~\ref{theorem:4.0.2} and Theorem~\ref{thm:expspds}.

\begin{figure}[htbp]
\centering
\includegraphics[width=0.85\textwidth]{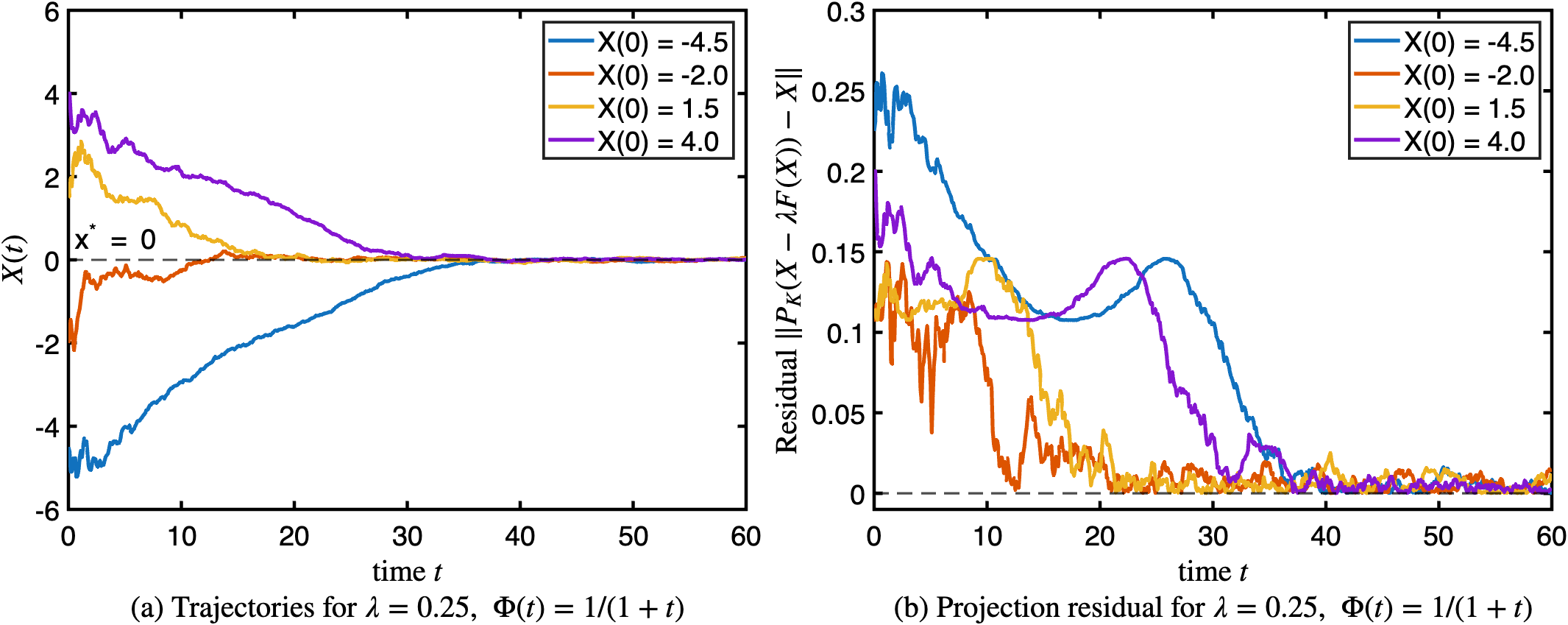}\par\vspace{6pt}
\includegraphics[width=0.85\textwidth]{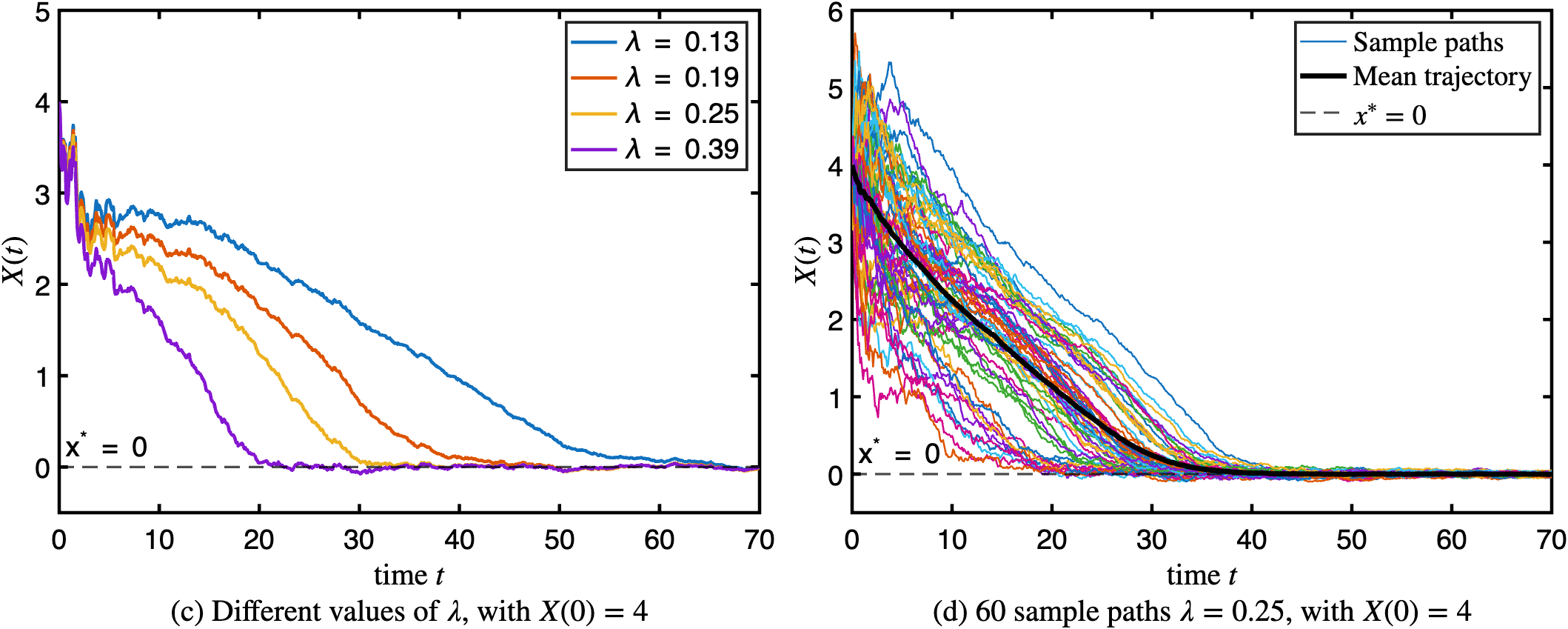}\par\vspace{6pt}
\caption{Simulation of \eqref{eq:spds} corresponding to Example~\ref{ex:spds} for \(F(X(t))=(e^{-X(t)^{2}}+0.2)X(t)\), with \(\Phi(t)=\frac{1}{1+t}\).}
\label{fig:spds-f1}
\end{figure}

We also present simulations for the time-state-dependent noise case of \eqref{eq:spds}, as well as trajectory simulations for the stochastic forward--backward system \eqref{eq:SFBDS} associated with a monotone inclusion problem. In addition, we include a numerical illustration for sparse signal recovery via \(\ell^{1}\)-regularization (see Example~\ref{ex:l1-signal}). Further details are provided in Section~\ref{sec:simulation}.
            
		\end{itemize}
		
		\subsection{Outline of the Paper}
		The paper is organized as follows. Section \ref{sec:preliminaries} recalls basic definitions and properties of projection operators, resolvent mappings, and monotone operators. Section \ref{sec:workdone} discusses the stochastic projected dynamical system for variational inequalities and establishes its well-posedness and long-term behaviour. Section \ref{sec:MI-setting} develops the stochastic resolvent system for the inclusion problem and provides the convergence analysis. Section~\ref{sec:application} discusses optimization models that arise as special cases, such as strongly pseudoconvex constrained problems and composite minimization, and illustrates how the general framework applies to each of them. In Section~\ref{sec:simulation} we present several numerical examples that demonstrate the qualitative behaviour predicted by our theoretical results. Finally, Section~\ref{sec:conclusion} offers some concluding remarks.

		\section{Notation and Preliminaries} \label{sec:preliminaries}
		
		This section reviews the definitions, lemmas, and auxiliary tools required for the analysis of variational inequalities, monotone inclusion problems, and their stochastic dynamical formulations. Throughout the paper, we work in the Euclidean space \(\mathbb{R}^d\), endowed with the standard inner product \(\langle \cdot , \cdot \rangle\) and the induced norm \(\|\cdot\|\). Let \(A : \mathbb{R}^d \rightrightarrows \mathbb{R}^d\) be a set-valued operator. Its graph is defined by 
        \[
        \operatorname{Gr} A := \{(x,u) \in \mathbb{R}^d \times \mathbb{R}^d : u \in A(x)\}.
        \]
        Finally, \(\mathcal{S}\) and \(\mathcal{M}\) denote the solution sets of the variational inequality~\eqref{eq:vi} and the monotone inclusion problem~\eqref{eq:MI}, respectively.

        The probabilistic setting is given by a filtered probability space \((\Omega, \mathcal{F}, \{\mathcal{F}_t\}_{t \ge 0}, \mathbb{P})\). For a random variable \(\xi : \Omega \to \mathbb{R}^d\), its expectation is defined by 
        \[
        \mathbb{E}[\xi] := \int_{\Omega} \xi(\omega)\, d\mathbb{P}(\omega), 
        \]
        and an event \(E \in \mathcal{F}\) is said to occur almost surely if \(\mathbb{P}(E)=1\). For \(q\ge 1\), we denote by \(L^q(\Omega;\mathbb{R}^d)\) the (Bochner) space of \(\mathbb{R}^d\)-valued random variables whose \(q\)-th moment (with respect to \(\mathbb{P}\)) is finite.
        A \(\mathbb{R}^d\)-valued stochastic process is a measurable mapping \(X : \Omega \times [0, +\infty) \to \mathbb{R}^d\), and we write \(X(t) := X(\cdot, t)\) for notational convenience.

		We now recall some well-known definitions that will be used throughout this paper.
		
		\begin{definition}\rm{(Projection Operator, \cite{bookfrancisco})}
			Let \( \mathbb{R}^d \) be a real Hilbert space and \( K \subset \mathbb{R}^d \) be a nonempty closed
			convex set. The projection onto \( K \), denoted \( P_K : \mathbb{R}^d \to K \), is defined by
			\[
			P_K(x) := \arg\min_{y \in K} \| x - y \|.
			\]
		\end{definition}
		
		\begin{lemma}\rm{\cite{bookfrancisco}} \label{lema1}
			Let \( F : \mathbb{R}^d \to \mathbb{R}^d \) be continuous, and let \(K\subset \mathbb{R}^d \) be a nonempty closed convex set. 
			Then, for any \(\lambda>0\), \(x^*\in K\) is a solution of \(\operatorname{VI}(F,K)\) if and only if
			\[
			P_K\bigl(x^*-\lambda F(x^*)\bigr)=x^*.
			\]
            
		\end{lemma}

\begin{definition}\rm{\cite{karamaradian1990}}
			Let \( F: K \subset \mathbb{R}^d \to \mathbb{R}^d \) be a mapping. Then:
			\begin{enumerate}[label=(\roman*)]
				\item \(F\) is strongly monotone on \(K\) if there exists \(\mu > 0\) such that \(\langle F(u) - F(v),\, u - v \rangle \ge \mu \|u - v\|^2 , \quad \forall\, u, v \in K.\)
				
				\item \(F\) is monotone on \(K\) if \(\langle F(u) - F(v),\, u - v \rangle \ge 0 , \quad \forall\, u, v \in K.\)
				
				\item \(F\) is strongly pseudo-monotone on \(K\) if there exists \(\mu>0\) such that \(\langle F(u),\, v - u \rangle \ge 0 
				\ \Rightarrow\ 
				\langle F(v),\, v - u \rangle \ge \mu \|v - u\|^2 , \quad \forall\, u, v \in K.\)
				
				\item \(F\) is pseudo-monotone on \(K\) if \(\langle F(u),\, v - u \rangle \ge 0 
				\ \Rightarrow\ 
				\langle F(v),\, v - u \rangle \ge 0, \quad \forall\, u, v \in K.\)
			\end{enumerate}
		\end{definition}

		\begin{remark} \label{rem:monotonicity-implications}
			The following implications hold:
			\[
			\text{(i)} \Rightarrow \text{(ii)}, \qquad
			\text{(i)} \Rightarrow \text{(iii)}, \qquad
			\text{(iii)} \Rightarrow \text{(iv)}, \qquad
			\text{(ii)} \Rightarrow \text{(iv)}.
			\]
		\end{remark}

        \begin{proposition}\rm{\cite{vuong2021}} \label{eq:prop401}
			Let \(K\) be a nonempty closed convex subset of \( \mathbb{R}^d \).  
			Let \(F : K \to \mathbb{R}^d\) be \(\mu\)-strongly pseudomonotone and \(L\)-Lipschitz continuous.
			Let \(x^*\) be the unique solution of \eqref{eq:vi}. Then for all \(\lambda > 0\) and
			\(x \in \mathbb{R}^d\),
			\begin{enumerate}[label=(\roman*)]
				\item \(\langle x - P_K(x - \lambda F(x)),\, x - x^* \rangle
				\ge
				\left(1 - \frac{\lambda L^2}{4\mu}\right)
				\| x - P_K(x - \lambda F(x)) \|^2. \label{eq:r1}\)
				\item
				\(\| x - x^* \|
				\le
				\left( \frac{1 + \lambda \mu + \lambda L}{\lambda \mu} \right)
				\| x - P_K(x - \lambda F(x)) \|. \label{eq:r2}\)
			\end{enumerate}
		\end{proposition}

		\begin{definition}\rm{(Set-Valued Operators, Monotonicity, and Resolvents \cite{bookcombettes})}
			Let \(A : \mathbb{R}^d \rightrightarrows \mathbb{R}^d\) be a set-valued operator.
			\begin{enumerate}[label=(\roman*)]
				
				\item 
				\(A\) is monotone if \(\langle x - y,\, u - v \rangle \ge 0,
				\quad \text{for all } (x,u),(y,v) \in \operatorname{Gr}A.\)
				
				\item 
				A monotone operator \(A\) is maximally monotone if its graph admits no proper monotone extension in \(\mathbb{R}^d \times \mathbb{R}^d\).
				
				\item 
				The resolvent of \(A\) is defined by \(J_A := (\operatorname{Id} + A)^{-1},\)
				where \(\operatorname{Id}\) denotes the identity map on \(\mathbb{R}^d\).  
				If \(A\) is maximally monotone, then \(J_A : \mathbb{R}^d \to \mathbb{R}^d\) is single-valued and maximally monotone.
				
			\end{enumerate}
		\end{definition}
		\begin{remark}
			The resolvent plays a central role in forward-backward systems, providing the implicit step associated with the monotone operator \(A\). Projection and proximal operators arise as special cases.
		\end{remark}
		\begin{definition} \rm{( Cocoercive \cite{bookcombettes})}
			A single-valued operator \(F : \mathbb{R}^{d} \to \mathbb{R}^{d}\) is said to be \(\rho\)-cocoercive, with \(\rho>0\), if \(\langle F(x) - F(y),\, x - y \rangle \ge \rho \, \|F(x) - F(y)\|^{2},
			\,\, \text{for all} \,\, x,y \in \mathbb{R}^{d}.\)
		\end{definition}

		\begin{remark} 
			It is clear that a \(\rho\)-cocoercive operator is \(\rho^{-1}\)-Lipschitz continuous; however, the converse does not hold in general, see Example \ref{ex:SFBDS}.
		\end{remark}

		The following definitions and moment-bounded space characterizations will be used to specify the trajectory solutions of the stochastic systems \eqref{eq:spds} and \eqref{eq:SFBDS}.

		\begin{definition}\rm{(Stochastic Process, \cite{bookoksendal})}
	A stochastic process is a measurable map
	\(X : [0,+\infty)\times\Omega \to \mathbb{R}^d\).
	Writing \(X(t) := X(t,\cdot)\):
	\begin{enumerate}[label=(\roman*)]
		\item If \(X(t)\) is \(\mathcal{F}_t\)-measurable for all \(t \ge 0\), then the process is adapted.
		\item If the mapping
		\((s,\omega)\mapsto X(s,\omega)\) is measurable with respect to
		\(\mathcal{B}([0,t])\otimes\mathcal{F}_t\) for each \(t \ge 0\), then the process is progressively measurable.
		\item If \(t\mapsto X(t,\omega)\) is continuous for almost every \(\omega\), then the process is continuous.
	\end{enumerate}
\end{definition}
		
		\begin{definition}\rm{(Equivalence of Processes, \cite{maulen-soto2024})}
			Two processes \(X,Y : [0,T]\times\Omega\to\mathbb{R}^d\) are equivalent if
			\(X(t)=Y(t)\) almost surely for every \(t\in[0,T]\). We write \(X\sim Y\).
			Define
			\[
			S_d^0[0,T] := \{ X : [0,T]\times\Omega\to \mathbb{R}^d 
			\mid X \text{ continuous and progressively measurable}\}/\!\sim,
			\]
			\[
			S_d^0 := \bigcap_{T>0} S_d^0[0,T].
			\]
		\end{definition}
		
		\begin{definition}\rm{(Moment-Bounded Process Space, \cite{maulen-soto2024})}
			For \(q>0\), define
			\[
			S_d^q[0,T]
			:= \left\{ X \in S_d^0[0,T] 
			\mid \mathbb{E}\Big[\sup_{t\in[0,T]} \|X(t)\|^q \Big] < \infty \right\},
			\qquad
			S_d^q := \bigcap_{T>0} S_d^q[0,T].
			\]
		\end{definition}
		\begin{remark}
			In later sections, we show that this moment-bounded process space is the natural state space for the solutions of both stochastic dynamical systems studied in this paper.
		\end{remark}
		
		
		\section{Convergence Analysis for the Stochastic Projected Dynamical System}\label{sec:workdone}

		In this section, we establish the main convergence results for the stochastic differential equation \eqref{eq:spds}, which is designed to solve the variational inequality problem \eqref{eq:vi}. As a preliminary step, we first ensure the existence and uniqueness of a trajectory solution to \eqref{eq:spds} in the space \(S_d^q\). This well-posedness result follows directly from the Lipschitz continuity of the operator \(F\) and the assumptions imposed on the diffusion coefficient \(\Phi(t,X(t))\) in \eqref{ass:H2}.

		\subsection{Existence and Uniqueness of the Stochastic Projected Dynamical System}\label{sec:exist-uniq-spds}
		The following theorem establishes the well-posedness of the stochastic dynamical system~\eqref{eq:spds} by invoking the general existence and uniqueness result stated in Theorem~\ref{eq:exitencetheorem}.
		\begin{theorem} \label{thm:EU-SPDS}
			Assume that \(F\) is \(L\)-Lipschitz continuous and that the diffusion coefficient satisfies \eqref{ass:H2}. Let \(X_0 \in L^{q}(\Omega;\mathbb{R}^d)\) for some \(q \ge 2\). Then the stochastic dynamical system \eqref{eq:spds} admits a unique global strong solution \(X \in S_d^{q}.\)
		\end{theorem}
		
		\begin{proof}
			We first rewrite \eqref{eq:spds} in the standard form
			\[
			dX(t) \;=\; b(t, X(t))\,dt \;+\; \sigma(t,X(t))\,dW(t),
			\ 
			b(t,X(t)):=P_K(X(t)-\lambda F(X(t))) - X(t),\ \sigma(t,X(t)):=\Phi(t,X(t)).
			\]
			Since \(P_K\) is everywhere defined and nonexpansive, \(b(t,0)=P_K(0 -\lambda F(0))-0\) is finite. By Assumption~\eqref{ass:H2}, \(\sup_{t\ge 0}\|\Phi(t,0)\|_{\mathrm{FB}}<\infty\).
			Hence,
			\[
			\sup_{t\ge 0}\bigl(\|b(t,0)\|+\|\sigma(t,0)\|_{\mathrm{FB}}\bigr)<\infty,
			\]
			thus verifying the first hypothesis of
			Theorem~\ref{eq:exitencetheorem}.
			Using the nonexpansiveness of \(P_K\) and the \(L\)-Lipschitz continuity of \(F\),
			we obtain
			\[
			\|P_K(X(t)-\lambda F(X(t))) - P_K(Y(t)-\lambda F(Y(t)))\|
			\le (1+\lambda L)\|X(t)-Y(t)\|.
			\]
			Therefore,
			\begin{align*}
			    \|b(t,X(t))-b(t,Y(t))\|
			&= \|P_K(X(t)-\lambda F(X(t))) - X(t) - (P_K(Y(t)-\lambda F(Y(t))) - Y(t))\|
			\\ &\le (2+\lambda L)\|X(t)-Y(t)\|.
			\end{align*}
			By Assumption~\eqref{ass:H2},
			\(\|\Phi(t,X(t))-\Phi(t,Y(t))\|_{\mathrm{FB}}\le C_\Phi\|X(t)-Y(t)\|\)
			for all \(t\in[0,T]\). Consequently,
			\[
			\|b(t,X(t))-b(t,Y(t))\|+\|\sigma(t,X(t))-\sigma(t,Y(t))\|_{\mathrm{FB}}
			\le (2+\lambda L+C_\Phi)\,\|X(t)-Y(t)\|,
			\]
			so the Lipschitz condition in
			Theorem~\ref{eq:exitencetheorem} holds with constant
			\(C_1=2+\lambda L+C_\Phi\).
            
			Since both the boundedness at the origin and the global Lipschitz conditions of
			Theorem~\ref{eq:exitencetheorem} are satisfied, the system \eqref{eq:spds}
			admits a unique global strong solution \(X\in S_d^q\).
		\end{proof}

		\subsection{Almost Sure Convergence of the Trajectories}
		The Itô formula stated below is fundamental for the Lyapunov analysis underlying the stability study of the system \eqref{eq:spds}.
		\begin{proposition}\label{prop:4.0.1}
			Let \( X(t) \) be a solution to \eqref{eq:spds}, and let
			\( \psi: [0,+\infty)\times\mathbb{R}^d \to \mathbb{R} \)
			be such that \( \psi(\cdot,x)\in C^1([0,+\infty)) \) for every
			\( x\in\mathbb{R}^d \) and \( \psi(t,\cdot)\in C^2(\mathbb{R}^d) \)
			for every \( t\ge0 \).
			Then \( \psi(t,X(t)) \) is an It\^o process and satisfies, for all \( t\ge0 \),
			\begin{align}
				\psi(t,X(t)) &= \psi(0,X(0))
				+ \int_0^t \frac{\partial \psi}{\partial s}(s,X(s))\,ds \notag\\
				&\quad + \int_0^t 
				\left\langle P_K(X(s)-\lambda F(X(s))) - X(s),\, \nabla\psi(s,X(s)) \right\rangle ds \notag\\
				&\quad + \int_0^t 
				\left\langle \Phi^\top(s,X(s)) \nabla\psi(s,X(s)),\, dW(s) \right\rangle \notag\\
				&\quad + \frac12 \int_0^t 
				\operatorname{tr}\!\left(\Phi(s,X(s))\Phi^\top(s,X(s))\nabla^2\psi(s,X(s))\right)\,ds.
				\label{eq:3.1}
			\end{align}
			Moreover, if \( \mathbb{E}[\psi(0,X(0))]<+\infty \), and for all \( T>0 \),
			\[
			\mathbb{E}\!\left[\int_0^T 
			\left\|\Phi^\top(s,X(s))\nabla\psi(s,X(s))\right\|^2 ds\right] < +\infty,
			\]
			then the stochastic integral
			\[
			\int_0^t 
			\left\langle \Phi^\top(s,X(s))\nabla\psi(s,X(s)),\, dW(s) \right\rangle
			\]
			is a continuous square-integrable martingale. Furthermore,
			\begin{align}
				\mathbb{E}[\psi(t,X(t))] &= \mathbb{E}[\psi(0,X(0))]
				+ \mathbb{E}\!\left[\int_0^t \frac{\partial \psi}{\partial s}(s,X(s))\,ds\right] \notag\\
				&\quad + \mathbb{E}\!\left[\int_0^t 
				\left\langle P_K(X(s)-\lambda F(X(s))) - X(s),\, \nabla\psi(s,X(s)) \right\rangle ds\right] \notag\\
				&\quad + \frac12 \mathbb{E}\!\left[\int_0^t 
				\operatorname{tr}\!\left(\Phi(s,X(s))\Phi^\top(s,X(s))\nabla^2\psi(s,X(s))\right) ds\right].
				\label{eq:expectation_phi}
			\end{align}
		\end{proposition}
		\begin{proof}
			The proof follows directly from the Itô formula and the Itô isometry as presented in \cite{bookoksendal}.
		\end{proof}
		
		We now state the main convergence result, showing that \(X(t)\) converges almost surely, as \(t \to \infty\), to an \(\mathcal{S}\)-valued random variable. The proof proceeds in several steps. First, we establish uniform-in-time moment bounds for the solution by combining It\^o’s formula with the Burkholder-Davis-Gundy inequality and the coercivity estimate of Proposition~\ref{eq:prop401}, applied to an appropriate Lyapunov function. Next, we invoke the martingale convergence theorem (Theorem~\ref{eq:theorem2310}) to show that, for every \(x^* \in \mathcal{S}\), the limit \(\lim_{t \to \infty} \|X(t)-x^*\|\) exists almost surely. This asymptotic stability property implies that the projection residual
		\[
		\|X(t)-P_K(X(t)-\lambda F(X(t)))\|
		\]
		vanishes almost surely as \(t \to \infty\). Finally, this residual convergence, together with continuity and compactness arguments, ensures that the entire trajectory converges almost surely to a random variable taking values in the solution set \(\mathcal{S}\).

		\begin{theorem}\label{theorem:4.0.2}
			Consider the stochastic differential equation \eqref{eq:spds}.  Assume that the mapping \(F : K \to \mathbb{R}^d\) is \(\mu\)-strongly pseudomonotone and 
			\(L\)-Lipschitz continuous on a nonempty, closed, and convex set \(K \subset \mathbb{R}^d\).  
			Let the parameter \(\lambda\) satisfy $0 < \lambda < \frac{4\mu}{L^{2}},$ and suppose that the diffusion coefficient \(\Phi(t,x)\) satisfies Assumption~\eqref{ass:H2}.  
			Let \(q \geq 2\), and assume that the initial condition \(X_0 \in L^q(\Omega; \mathbb{R}^d)\) is 
			\(\mathcal{F}_0\)-measurable. Then the stochastic dynamical system \eqref{eq:spds} admits a unique solution $X \in S_d^q.$ If, in addition,
			\[
			\Phi_\infty(t) := \sup_{x \in \mathbb{R}^d} \| \Phi(t, x) \|_{\mathrm{FB}} \in L^2([0,+\infty)),
			\]
			then the following assertions hold:
			\begin{enumerate}[label=(\roman*)]
				\item 
				\[
				\mathbb{E}\left[ \sup_{t \geq 0} \|X(t)\|^q \right] < +\infty.
				\]
				
				\item 
				For every \(x^* \in \mathcal{S}\), the limit $\lim_{t \to +\infty} \|X(t) - x^*\|$
				exists almost surely, and moreover
				\[
				\sup_{t \geq 0} \|X(t)\| < +\infty \quad \text{almost surely}.
				\]
				
				\item 
				\[
				\lim_{t \to +\infty} 
				\| P_K(X(t) - \lambda F(X(t))) - X(t) \| = 0
				\quad \text{almost surely}.
				\]
				
				\item 
				There exists an \(\mathcal{S}\)-valued random variable \(X^*\) such that
				\[
				\lim_{t \to +\infty} X(t) = X^*
				\quad \text{almost surely}.
				\]
			\end{enumerate}
		\end{theorem}
		\begin{proof}
			The existence and uniqueness of a strong solution to~\eqref{eq:spds} are established in Theorem~\ref{thm:EU-SPDS}. Moreover, since \(F\) is strongly pseudomonotone and continuous, it follows from Theorem~\ref{thm:VI-unique-Rd} that the solution set \(\mathcal{S}\) of the variational inequality~\eqref{eq:vi} is nonempty.
			
			\vspace{-0.4cm}
			\paragraph{}
			\noindent
			\textbf{Proof of (i).}
			Let \(x^* \in \mathcal{S}\) be fixed, and consider the quadratic function
			\[
			\psi(x) := \tfrac12 \|x - x^*\|^2,
			\]
			which is used as a Lyapunov-type (or ``anchor'') function to quantify the distance of the state \(x\) from the reference point \(x^*\).
			Applying the It\^o formula, namely \eqref{eq:3.1} in Proposition~\ref{prop:4.0.1}, we obtain
			\begin{align} \label{eq:r4.5}
				\psi(X(t)) &= \psi(X_0) 
				+ \underbrace{\frac{1}{2} \int_0^t \operatorname{tr} \left( V(s, X(s)) \right) ds}_{A_t}
				- \underbrace{\int_0^t \left\langle  X(s)-P_K\left(X(s) - \lambda F(X(s))\right), X(s) - x^* \right\rangle ds}_{U_t} \notag \\
				&\quad + \underbrace{\int_0^t \left\langle \Phi^\top(s, X(s))(X(s) - x^*), dW(s) \right\rangle}_{N_t},
			\end{align}
			where \(V(t,x) := \Phi(t, x)\Phi(t, x)^\top\).
            
			Observe that \(0 \leq \operatorname{tr}(V(s, X(s))) \leq \Phi_\infty^2(s)\). Moreover, the term \(U_t\) is nonnegative under the stepsize restriction
			\(0 < \lambda < \frac{4\mu}{L^2}\), in view of inequality~\ref{eq:r1} from Proposition~\ref{eq:prop401}. Consequently, we deduce that
			\[
			\psi(X(t)) \leq \psi(X_0) + \frac{1}{2} \int_0^{+\infty} \Phi_\infty^2(s)\, ds + N_t.
			\]
			Raising both sides to the power \(q/2\) and using the inequality
			\[
			(a + b + c)^{q/2} \leq 3^{(q - 2)/2} \left( a^{q/2} + b^{q/2} + c^{q/2} \right),
			\]
			we obtain
			\begin{equation} \label{eq:X-bound-nu}
				\|X(t) - x^*\|^q \leq 3^{(q - 2)/2} \left( \|X_0 - x^*\|^q + \left( \int_0^{+\infty} \Phi_\infty^2(s)\, ds \right)^{q/2} + 2^{q/2} |N_t|^{q/2} \right).
			\end{equation}
			Let \(T > 0\). Taking the supremum over \(t \in [0, T]\) and then the expectation yields
			\begin{equation} \label{eq:sup-nu-bound}
				\mathbb{E} \left[ \sup_{t \in [0, T]} \|X(t) - x^*\|^q \right]
				\leq 3^{(q - 2)/2} \, \mathbb{E} \left( \|X_0 - x^*\|^q 
				+ \left( \int_0^{+\infty} \Phi_\infty^2(s)\, ds \right)^{q/2}
				+ 2^{q/2} \sup_{t \in [0, T]} |N_t|^{q/2} \right).
			\end{equation}
			Let \(p \ge 1\) and let \(N_t=\int_0^t \langle g(s),\,dW(s)\rangle\) be a continuous martingale with
			\(g(s):=\Phi^\top(s,X(s))(X(s)-x^*)\). By the Burkholder-Davis-Gundy inequality (see Proposition~\ref{eq:prop238}), there exists a constant \(C_p>0\) such that
			\begin{equation}\label{eq:BDG-general}
				\mathbb{E}\Big[\sup_{0\le u\le T}|N_u|^{p}\Big]
				\;\le\; C_p\,\mathbb{E}\!\Big[\langle N\rangle_T^{p/2}\Big]
				\;=\; C_p\,\mathbb{E}\!\Big[\Big(\int_0^T \|g(s)\|^2\,ds\Big)^{p/2}\Big].
			\end{equation}
			In the present setting,
			\[
			\|g(s)\|^2
			= \big\|\Phi^\top(s,X(s))(X(s)-x^*)\big\|^2
			\le \|\Phi(s,X(s))\|_{\mathrm{FB}}^{\,2}\,\|X(s)-x^*\|^2
			\le \Phi_\infty(s)^2\,\|X(s)-x^*\|^2.
			\]
			Therefore, choosing \(p=q/2\) gives
			\begin{equation}\label{eq:BDG-ours}
				\mathbb{E}\Big[\sup_{0\le u\le T}|N_u|^{q/2}\Big]
				\;\le\; C_{q/2}\,
				\mathbb{E}\!\Bigg[\Big(\int_0^T \Phi_\infty(s)^2\,\|X(s)-x^*\|^2\,ds\Big)^{q/4}\Bigg].
			\end{equation}
			Substituting this estimate into \eqref{eq:sup-nu-bound} yields
			\begin{align*}
				\mathbb{E} \left[ \sup_{t \in [0, T]} \|X(t) - x^*\|^q \right]
				&\leq 3^{(q - 2)/2} \left\{ \mathbb{E}\left( \|X_0 - x^*\|^q + \left( \int_0^{+\infty} \Phi_\infty^2(s)\, ds \right)^{q/2} \right) \right. \\
				&\quad \left. + 2^{q/2} C_{q/2} \, \mathbb{E} \left[ \sup_{t \in [0, T]} \|X(t) - x^*\|^{q/2} \left( \int_0^{+\infty} \Phi_\infty^2(s)\, ds \right)^{q/4} \right] \right\}.
			\end{align*}
			Applying Young’s inequality, \( ab \leq \frac{a^2}{2K} + \frac{K b^2}{2} \) for any \( K > 0 \), we obtain
			\begin{align*}
				\mathbb{E} \left[ \sup_{t \in [0, T]} \|X(t) - x^*\|^q \right]
				&\leq 3^{(q - 2)/2} \, \mathbb{E} \left( \|X_0 - x^*\|^q 
				+ \left( \int_0^{+\infty} \Phi_\infty^2(s)\, ds \right)^{q/2} \right) \\
				&\quad + \frac{1}{2} \mathbb{E} \left[ \sup_{t \in [0, T]} \|X(t) - x^*\|^q \right]
				+ 2 \cdot 6^{q - 2} C_{q/2}^2 \left( \int_0^{+\infty} \Phi_\infty^2(s)\, ds \right)^{q/2}.
			\end{align*}		
            Simplifying the expression leads to
			\begin{align} \label{eq:final-sup-bound}
				\mathbb{E} \left[ \sup_{t \in [0,T]} \| X(t) - x^* \|^q \right]
				\leq 
				k_1 \, \mathbb{E}  \| X_0 - x^* \|^q 
				+ (k_1 + k_2)\left( \int_0^{+\infty} \Phi_\infty^2(s) \, ds \right)^{q/2},
			\end{align}
			where \(k_1 := 2 \cdot 3^{\frac{q - 2}{2}}\) and \(k_2 := 4 \cdot 6^{q - 2} \, C_{q /2}^{2}\).
            
			Since the right-hand side of \eqref{eq:final-sup-bound} does not depend on \(T\), applying \(\liminf_{T \to +\infty}\) together with Fatou’s lemma yields
\begin{align}
\mathbb{E} \left[ \liminf_{T \to +\infty} \sup_{t \in [0, T]}\|X(t) - x^*\|^q \right]
&\leq \liminf_{T \to +\infty} \mathbb{E} \left[ \sup_{t \in [0, T]} \|X(t) - x^*\|^q \right] \nonumber \\
& \le k_1 \, \mathbb{E}  \| X_0 - x^* \|^q 
+ (k_1 + k_2)\left( \int_0^{+\infty} \Phi_\infty^2(s) \, ds \right)^{q/2},
\label{eq:fatous_lemma}
\end{align}
which is finite since \(\Phi_\infty \in L^2([0, +\infty))\).

Now observe that for every fixed \(t \ge 0\), whenever \(T \ge t\),
\[
Y_T
:=
\sup_{s \in [0,T]} \|X(s) - x^*\|^q
\ge
\|X(t) - x^*\|^q.
\]
Hence,
\[
\liminf_{T \to +\infty} Y_T
\ge
\|X(t) - x^*\|^q,
\qquad \forall\, t \ge 0.
\]
Taking the supremum over \(t \ge 0\), we obtain
\[
\liminf_{T \to +\infty} Y_T
\ge
\sup_{t \ge 0} \|X(t) - x^*\|^q.
\]
Therefore, by \eqref{eq:fatous_lemma},
\[
\mathbb{E}\!\left[\sup_{t \ge 0} \|X(t) - x^*\|^q\right]
\le
\mathbb{E} \left[ \liminf_{T \to +\infty} \sup_{t \in [0, T]}\|X(t) - x^*\|^q \right]
< +\infty.
\]

Finally, by the triangle inequality, we conclude that
\[
\mathbb{E}\left[\sup_{t \ge 0} \|X(t)\|^q \right] < +\infty.
\]
This completes the proof of assertion~(i).
			
			\vspace{-0.4cm}
			\paragraph{}
			\noindent
			\textbf{Proof of (ii).} 
			Using assertion~(i) with \(q=2\), together with the assumption
			\[
			\Phi_{\infty} := \sup_{x \in \mathbb{R}^d} \| \Phi(\cdot, x) \|_{\mathrm{FB}} \in L^2([0, +\infty)),
			\]
			we infer that the process \(N_t\) is a square-integrable continuous martingale. Moreover,
			\begin{equation} \label{eq:At_finite}
				\lim_{t \to +\infty} A_t < +\infty.
			\end{equation}
			Consequently, by applying Theorem~\ref{eq:theorem2310} to~\eqref{eq:r4.5}, we deduce that
			\begin{equation} \label{eq:4.4}
				\int_0^{+\infty} \left\langle X(s) - P_K\!\left(X(s) - \lambda F(X(s))\right),\, X(s) - x^* \right\rangle ds \leq +\infty
				\quad \text{almost surely}.
			\end{equation}
			Furthermore, for each \(x^* \in \mathcal{S}\), there exists a measurable set \(\Omega_{x^*} \in \mathcal{F}\) with \(\mathbb{P}(\Omega_{x^*}) = 1\) such that
			\begin{equation} \label{eq:convergence_property}
				\lim_{t \to +\infty} \|X(\omega, t) - x^*\|
				\text{ exists for all } \omega \in \Omega_{x^*}.
			\end{equation}
			Our next objective is to establish the almost sure boundedness
			\begin{equation} \label{eq:uniform_boundedness_goal}
				\sup_{t \geq 0} \|X(t)\| < +\infty
				\quad \text{almost surely}.
			\end{equation}
			Since \(\mathbb{R}^d\) is separable, there exists a countable dense subset
			\(Z \subseteq \mathcal{S}\) such that \(\overline{Z} = \mathcal{S}\).
			For each \(z \in Z\), define
			\begin{equation} \label{eq:def_omegaz}
				\Omega_z := \bigl\{\, \omega \in \Omega : \lim_{t \to +\infty} \| X(\omega, t) - z \|
				\text{ exists and is finite} \,\bigr\}.
			\end{equation}
			By Theorem~\ref{eq:theorem2310}, we have \(\mathbb{P}(\Omega_z) = 1\) for every \(z \in Z\).
			
			We now introduce
			\begin{equation} \label{eq:omega_tilde}
				\widetilde{\Omega} := \bigcap_{z \in Z} \Omega_z.
			\end{equation}
			Since \(Z\) is countable, it follows that
			\begin{equation} \label{eq:union_bound}
				\mathbb{P}(\widetilde{\Omega}) = 1 - \mathbb{P}\!\left(\bigcup_{z \in Z} \Omega_z^c\right)
				\geq 1 - \sum_{z \in Z} \mathbb{P}(\Omega_z^c) = 1.
			\end{equation}
			Fix an arbitrary \(x^* \in \mathcal{S}\). By density of \(Z\), there exists a sequence
			\((z_k)_{k \in \mathbb{N}} \subseteq Z\) such that \(z_k \to x^*\).
			In view of~\eqref{eq:convergence_property}, for each \(k \in \mathbb{N}\) there exists a mapping
			\begin{equation} \label{eq:4.6}
				\theta_k : \Omega_{z_k} \to [0, +\infty)
				\quad \text{such that} \quad
				\lim_{t \to +\infty} \|X(\omega, t) - z_k\| = \theta_k(\omega),
				\quad \text{for all } \omega \in \Omega_{z_k}.
			\end{equation}
			Let \(\omega \in \widetilde{\Omega}\). Since \(\widetilde{\Omega} \subseteq \Omega_{z_k}\) for all
			\(k \in \mathbb{N}\), the triangle inequality combined with~\eqref{eq:4.6} yields
			\begin{equation} \label{eq:lim_bounds}
				\theta_k(\omega) - \|z_k - x^*\|
				\leq \liminf_{t \to +\infty} \|X(\omega, t) - x^*\|
				\leq \limsup_{t \to +\infty} \|X(\omega, t) - x^*\|
				\leq \theta_k(\omega) + \|z_k - x^*\|.
			\end{equation}
			Passing to the limit as \(k \to +\infty\), we obtain
			\begin{equation} \label{eq:limit_match}
				\limsup_{k \to +\infty} \theta_k(\omega)
				\leq \liminf_{t \to +\infty} \|X(\omega, t) - x^*\|
				\leq \limsup_{t \to +\infty} \|X(\omega, t) - x^*\|
				\leq \liminf_{k \to +\infty} \theta_k(\omega).
			\end{equation}
			This shows that \(\lim_{k \to +\infty} \theta_k(\omega)\) exists on \(\widetilde{\Omega}\), and hence
			\begin{equation} \label{eq:limit_exists}
				\lim_{t \to +\infty} \|X(\omega, t) - x^*\|
				= \lim_{k \to +\infty} \theta_k(\omega).
			\end{equation}
			Moreover, there exists a measurable set \(\Omega_{\mathrm{cont}} \in \mathcal{F}\) with
			\(\mathbb{P}(\Omega_{\mathrm{cont}}) = 1\) such that the mapping
			\(t \mapsto X(\omega,t)\) is continuous for every \(\omega \in \Omega_{\mathrm{cont}}\).
			Fix \(x^* \in \mathcal{S}\). Since the limit exists, for each
			\(\omega \in \widetilde{\Omega} \cap \Omega_{\mathrm{cont}}\) there exists \(T(\omega)\) such that
			\begin{equation} \label{eq:post_limit_bound}
				\|X(\omega, t) - x^*\|
				\leq 1 + \lim_{k \to +\infty} \theta_k(\omega),
				\quad \text{for all } t \geq T(\omega).
			\end{equation}
			On the other hand, continuity of \(X(\omega,\cdot)\) implies, by Bolzano’s theorem, that
			\begin{equation} \label{eq:max_on_finite_interval}
				\sup_{t \in [0, T(\omega)]} \|X(\omega, t)\|
				= \max_{t \in [0, T(\omega)]} \|X(\omega, t)\|
				=: g(\omega) < +\infty.
			\end{equation}
			Combining the above estimates, we conclude that
			\begin{equation} \label{eq:final_uniform_bound}
				\sup_{t \geq 0} \|X(\omega, t)\|
				\leq \max \Bigl\{ g(\omega),\ 1 + \lim_{k \to +\infty} \theta_k(\omega) + \|x^*\| \Bigr\}
				< +\infty.
			\end{equation}

			\vspace{-0.4cm}
			\paragraph{}
			\noindent
			{\bf Proof of (iii).}
			Let us define
			\[
			M_t := \int_0^t \Phi(s, X(s))\,dW(s).
			\]
			Then \((M_t)_{t\ge0}\) is a continuous \((\mathcal{F}_t)\)-martingale. By the It\^o isometry,
			\[
			\mathbb{E}|M_t|^2 
			= \mathbb{E}\!\int_0^t \|\Phi(s, X(s))\|_{\mathrm{FB}}^2\,ds
			\le \mathbb{E}\!\int_0^{+\infty} \Phi_\infty^2(s)\,ds
			< +\infty, \quad \forall t \ge 0,
			\]
			where \(\Phi_\infty(t) := \sup_{x\in\R^d}\|\Phi(t,x)\|_{\mathrm{FB}}\), and we assume \(\Phi_\infty\in L^2([0,+\infty))\).
			Therefore, by Theorem \ref{thm:A3-Doob}, there exists an \(\mathcal{F}_\infty\)-measurable random variable \(M_\infty\) such that
			\[
			\mathbb{E}|M_\infty|^2 < +\infty,
			\qquad
			\exists\,\Omega_M\in\mathcal{F}\text{ with }\mathbb{P}(\Omega_M)=1
			\text{ and } \lim_{t\to+\infty}M_t(\omega)=M_\infty(\omega),\ \forall\,\omega\in\Omega_M.
			\]
			\vspace{1ex}
			Moreover, Proposition~\ref{eq:prop401} ensures that
			\[
			\big\langle X(t) - P_K\!\big(X(t) - \lambda F(X(t))\big),\, X(t) - x^* \big\rangle
			\;\ge\;
			\left(1 - \frac{\lambda L^2}{4\mu}\right)
			\big\| X(t) - P_K\!\big(X(t) - \lambda F(X(t))\big) \big\|^2 .
			\]
			Since \(0<\lambda<\frac{4\mu}{L^2}\), the factor on the right-hand side is strictly positive. In addition, by \eqref{eq:4.4} there exists a set
			\(\Omega_P \in \mathcal{F}\) with \(\mathbb{P}(\Omega_P)=1\) such that
			\begin{equation}\label{eq:L2_convergence}
				\big\| X(\omega,\cdot)
				- P_K\!\big(X(\omega,\cdot)-\lambda F(X(\omega,\cdot))\big) \big\|
				\in L^2([0,+\infty)),
				\qquad \forall\, \omega \in \Omega_P .
			\end{equation}
			Set
			\[
			\Omega_{\mathrm{conv}} := 
			\widetilde{\Omega}\cap\Omega_{\mathrm{cont}}\cap\Omega_P\cap\Omega_M,
			\qquad
			\mathbb{P}(\Omega_{\mathrm{conv}})=1.
			\]
			Fix \(\omega\in\Omega_{\mathrm{conv}}\) and introduce
			\[
			r_\omega(t):=\|X(\omega,t)-P_K(X(\omega,t)-\lambda F(X(\omega,t)))\|,
			\quad t\ge0.
			\]
			By~\eqref{eq:L2_convergence}, we have \(r_\omega\in L^2([0,+\infty))\), and consequently
			\begin{equation}\label{eq:liminf_zero}
				\liminf_{t\to+\infty}r_\omega(t)=0.
			\end{equation}
			We next prove that \(\limsup_{t\to+\infty}r_{\omega}(t)=0\). Suppose, to the contrary, that there exists \(\omega_0 \in \Omega_{conv}\) such that
			\(\limsup_{t\to+\infty}r_{\omega_0}(t)>0\).
			Then Lemma~\ref{lem:2.3.10} yields a constant \(\delta>0\) and a sequence \((t_k)_{k\in\mathbb{N}}\) such that
			\(t_k\to+\infty\), \(t_{k+1}-t_k>1\), and \(r_{\omega_0}(t_k)>\delta\) for all \(k\).
			Choose
			\[
			\varepsilon\in\Bigl(0,\min\Bigl\{\frac{\delta^2}{4(2+\lambda L)^2},1\Bigr\}\Bigr).
			\]
			Since \(M_t({\omega_0})\to M_\infty({\omega_0})\) and \(r_{\omega_0}\in L^2([0,+\infty))\), there exists \(k'\in\mathbb{N}\) such that for every \(k\ge k'\),
			\begin{equation}\label{eq:martingale_bound}
				\sup_{t\ge t_k}|M_t({\omega_0})-M_{t_k}({\omega_0})|^2<\frac{\varepsilon}{4}
				\quad\text{and}\quad
				\int_{t_k}^{+\infty}r_{\omega_0}(s)^2\,ds\le\tfrac12.
			\end{equation}
			For any \(t\in[t_k,t_k+\frac{\varepsilon}{2}]\) with \(k\ge k'\), the dynamics \eqref{eq:spds} imply
			\begin{equation}\label{eq:path_bound}
				\|X({\omega_0},t)-X({\omega_0},t_k)\|^2
				\le 2(t-t_k)\!\int_{t_k}^{t}\!r_{\omega_0}(s)^2\,ds
				+2|M_t({\omega_0})-M_{t_k}({\omega_0})|^2
				\le (t-t_k)+\frac{\varepsilon}{2}\le\varepsilon.
			\end{equation}
			Because \(P_K\) is firmly nonexpansive and \(F\) is \(L\)-Lipschitz, the map
			\(x\mapsto x-P_K(x-\lambda F(x))\) is \((2+\lambda L)\)-Lipschitz. Hence,
			\[
			|r_{\omega_0}(t)-r_{\omega_0}(t_k)|
			\le (2+\lambda L)\|X({\omega_0},t)-X({\omega_0},t_k)\|
			\le (2+\lambda L)\sqrt{\varepsilon}.
			\]
			With the above choice of \(\varepsilon\), we have \((2+\lambda L)\sqrt{\varepsilon} < \frac{\delta}{2}\), and thus
			\(r_{\omega_0}(t)\ge\delta/2\) for all \(t\in[t_k,t_k+\frac{\varepsilon}{2}]\).
			Since the intervals \([t_k,t_k+\frac{\varepsilon}{2}]\) are disjoint, it follows that
			\[
			\int_0^{+\infty}r_{\omega_0}(s)^2\,ds
			\ge\sum_{k\ge k'}\int_{t_k}^{t_k+ \frac{\varepsilon}{2}}\!r_{\omega_0}(s)^2\,ds
			\ge\sum_{k\ge k'}\frac{\delta^2}{4}\frac{\varepsilon}{2}=+\infty,
			\]
			which contradicts~\eqref{eq:L2_convergence}. Therefore,
			\begin{equation}\label{eq:limsup_zero}
				\limsup_{t\to+\infty}r_{\omega}(t)=0, \quad \text{for all} \,\, \omega \in \Omega_{conv}
			\end{equation}
			Combining~\eqref{eq:liminf_zero} and~\eqref{eq:limsup_zero}, we obtain
			\[
			\lim_{t\to+\infty}
			r_{\omega}(t)=0, \quad \text{for all} \,\, \omega \in \Omega_{conv}.
			\]
			Equivalently,
			\begin{equation}\label{eq:final_convergence}
				\lim_{t\to+\infty}
				\|P_K(X(t)-\lambda F(X(t)))-X(t)\|=0
				\quad\text{almost surely.}
			\end{equation}
			
			\vspace{-0.4cm}
			\paragraph{}
			\noindent
			\textbf{Proof of (iv).} 
		Let \(\omega \in \Omega_{\text{conv}}\) be arbitrary. Since \(X(\omega, \cdot)\) is continuous and bounded, we can select an increasing sequence \((t_k)_{k \in \mathbb{N}} \subset [0, +\infty)\) such that
		\[
		t_k \to +\infty \quad \text{and} \quad X(\omega, t_k) \to \widetilde{X}(\omega).
		\]
		We show that \(\widetilde{X}(\omega) \in \mathcal{S}\). Indeed, using the convergence
		\begin{equation} \label{eq:iv_conv}
			\lim_{t \to +\infty} \left\| P_K\left(X(\omega, t) - \lambda F(X(\omega, t))\right) - X(\omega, t) \right\| = 0,
		\end{equation}
		together with the continuity of \(F\) and \(P_K\), we obtain
		\[
		\lim_{k \to +\infty} \left\| P_K\left(X(\omega, t_k) - \lambda F(X(\omega, t_k))\right) - X(\omega, t_k) \right\| = 0,
		\]
		and hence
		\[
		\left\| P_K\left(\widetilde{X}(\omega) - \lambda F(\widetilde{X}(\omega))\right) - \widetilde{X}(\omega) \right\| = 0.
		\]
		Therefore,
		\begin{equation} \label{eq:fixed_point}
			\widetilde{X}(\omega) = P_K\left(\widetilde{X}(\omega) - \lambda F(\widetilde{X}(\omega))\right)
			\quad \Rightarrow \quad \widetilde{X}(\omega) \in \mathcal{S}.
		\end{equation}
		Consequently, Opial’s Lemma~\ref{lem:opial} implies that for every \(\omega \in \Omega_{\text{conv}}\),
		\begin{equation} \label{eq:strong_conv}
			\lim_{t \to +\infty} X(\omega, t) = X^*(\omega), \quad \text{for some } X^*(\omega) \in \mathcal{S}.
		\end{equation}
		Define
		\[
		X^*(\omega) := \lim_{t \to +\infty} X(\omega, t), \quad \omega \in \Omega_{\text{conv}}.
		\]
		Since \(\mathbb{P}(\Omega_{\text{conv}}) = 1\), it follows that
		\begin{equation} \label{eq:as_conv}
			X(t) \to X^* \quad \text{almost surely, with } X^* \in \mathcal{S}.
		\end{equation}
		Hence, the proof is complete.
		
		\end{proof}
		\subsection{Convergence Rates in Expectation for the Stochastic Projected Dynamical System}		\label{sec:expoSPDS}
		In this subsection, we complement the almost sure convergence result by establishing quantitative rates in expectation for the stochastic dynamics \eqref{eq:spds}. Using the inequality in Proposition~\ref{eq:prop401}, the comparison Lemma~\ref{lem:comparison}, and the Lyapunov structure identified in Theorem~\ref{theorem:4.0.2}, we obtain upper bounds on the ergodic residual and exponential decay estimates for the mean-square distance to the solution.
		\begin{theorem}  \label{thm:expspds}
			Consider the equation \eqref{eq:spds} under the assumptions that both \(F\) and \(\Phi(t, X(t))\) are same  as stated in Theorem~\ref{theorem:4.0.2}. Additionally, assume  \(0 < \lambda < \frac{4\mu}{L^2}\). 
			Then there exist positive constants  
			\[
			\beta:=\Big(1-\frac{\lambda L^2}{4\mu}\Big)\!,
			\qquad
			\eta:=\Big(1-\frac{\lambda L^2}{4\mu}\Big)\!
			\left(\frac{\lambda \mu}{1+\lambda \mu+\lambda L}\right)^{\!2},
			\]
			such that the following holds for the trajectory \( X \in {S}^2_d \) of \eqref{eq:spds} and \(x^* \in \mathcal{S}\):
			\begin{enumerate}[label=(\roman*)]
				\item  If \( \mathfrak{C} > 0 \) and \(\|\Phi(t,x)\|_{\mathrm{FB}}\le \mathfrak{C}\) \, for all \(t\ge0\), \(x\in\mathbb{R}^d\), then
				\[
				\mathbb{E}\!\left[\frac{1}{t}\int_0^t \big\|X(s)-P_K\!\big(X(s)-\lambda F(X(s))\big)\big\|^2\,ds\right]
				\;\le\; \frac{\mathbb{E}\big[\mathrm{dist}(X_0,\mathcal{S})^2\big]}{2\beta\,t} \;+\; \frac{(\mathfrak{C})^2}{2\beta}.
				\]
				
				\noindent Moreover, if \(\Phi_\infty(t):=\sup_{x\in\mathbb{R}^d}\|\Phi(t,x)\|_{\mathrm{FB}}\in L^2([0,+\infty))\), then
				\[
				\mathbb{E}\!\left[  \frac{1}{t}\, \int_0^t \Bigl\|X(s)-P_K\!\bigl(X(s)-\lambda F(X(s))\bigr)\Bigr\|^2\,ds\right]
				= \mathcal{O}\!\left(\frac{1}{t}\right),
				\qquad \text{as } t \to +\infty.
				\]
				\item If \( \mathfrak{C} > 0 \) and  \( \|\Phi(t, x)\|_{\mathrm{FB}} \leq \mathfrak{C}, \quad \text{for all } t \geq 0,  \, \, x \in \mathbb{R}^d, \) then 
				\[
				\mathbb{E}[\|X(t) - x^*\|^2] \leq \mathbb{E}\left[\|X_0 - x^*\|^2\right]  e^{-2\eta t} + \frac{(\mathfrak{C})^2}{2\eta}, \quad \text{for all } t \geq 0,
				\]
				If, in addition, \(\Phi_\infty(t) := \sup_{x\in\mathbb{R}^d} \|\Phi(t, x)\|_{\mathrm{FB}}\) is nonincreasing and vanishes at infinity, then for every \(\theta \in (0, 1),\)
\[
\mathbb{E}\big[\|X(t) - x^*\|^2\big] 
\le 
\mathbb{E}\big[\|X_0 - x^*\|^2\big] e^{-2\eta t} 
+ \frac{C^2}{2\eta} e^{-2\eta(1-\theta)t} 
+ \frac{\Phi_\infty^2(\theta t)}{2\eta}, 
\quad \text{for all } t \ge 0.
\]
			\end{enumerate}
		\end{theorem}
		\vspace{-0.4cm}
		\paragraph{}
		\noindent
		\textbf{Proof of (i)}
	Let \(\psi(X(t)) := \tfrac{1}{2}\|X(t) - x^{*}\|^{2}\) and define \(G(t) := \mathbb{E}[\psi(X(t))]\). Set \( V(t,x) := \Phi(t,x)\,\Phi(t,x)^{\top} \).
	By invoking \eqref{eq:expectation_phi} from Proposition~\ref{prop:4.0.1}, we obtain
	\begin{align}
		G(t)   &=G(0) -\mathbb{E} \left[ \int_0^t \left\langle X(s) - P_K\left(X(s) - \lambda F(X(s))\right),\, X(s) - x^* \right\rangle ds \right] \notag \\
		&\quad + \frac{1}{2} \mathbb{E} \left[ \int_0^t \operatorname{tr}\left(V(s, X(s))\right) ds \right]. \label{eq:G_diff}
	\end{align}
	Using inequality~\ref{eq:r1} from Proposition~\ref{eq:prop401}, this yields
	\begin{align}
		G(t)  &\leq  G(0)-\left(1 - \frac{\lambda L^2}{4\mu} \right) 
		\mathbb{E} \left[ \int_0^t \left\| X(s) - P_K\left(X(s) - \lambda F(X(s)) \right) \right\|^2 ds \right] \notag \\
		&\quad + \frac{1}{2} \mathbb{E} \left[ \int_0^t \operatorname{tr}\left(V(s, X(s))\right) ds \right]. \label{eq:4.9}
	\end{align}
	Rearranging the above inequality, we arrive at
	\begin{align}
		G(t) + \left(1 - \frac{\lambda L^2}{4\mu} \right) 
		\mathbb{E} \left[ \int_0^t \left\| X(s) - P_K\left(X(s) - \lambda F(X(s)) \right) \right\|^2 ds \right ]
		&\leq  G(0) \notag \\ 
		&\quad + \frac{1}{2} \mathbb{E} \left[ \int_0^t \operatorname{tr}\left(V(s, X(s))\right) ds \right]. \label{eq:4.10}
	\end{align}
	From \eqref{eq:4.10} and the nonnegativity of \(G(t)\), it follows that
	\begin{equation}\label{eq:ergodic-pre}
		\Bigl(1-\tfrac{\lambda L^2}{4\mu}\Bigr)\,
		\mathbb{E}\!\left[\int_0^t \Bigl\|X(s)-P_K\!\bigl(X(s)-\lambda F(X(s))\bigr)\Bigr\|^2\,ds\right]
		\;\le\;
		G(0)\;+\;\frac{1}{2}\,\mathbb{E}\!\left[\int_0^t \operatorname{tr}\bigl(V(s,X(s))\bigr)\,ds\right].
	\end{equation}
	Moreover, since \(\|\Phi(t,x)\|_{\mathrm{FB}} \le \mathfrak{C}\) for all \(t \ge 0\) and \(x \in \mathbb{R}^d\), we have
	\[
	\mathbb{E}\!\left[\int_0^t \operatorname{tr}\bigl(V(s,X(s))\bigr)\,ds\right]
	=\mathbb{E}\!\left[\int_0^t \|\Phi(s,X(s))\|_{\mathrm{FB}}^2\,ds\right]
	\le (\mathfrak{C})^2\,t.
	\]
	Dividing \eqref{eq:ergodic-pre} by \(t\beta\), we obtain
	\begin{equation}\label{eq:ergodic-a}
		\mathbb{E}\!\left[  \frac{1}{t}\, \int_0^t \Bigl\|X(s)-P_K\!\bigl(X(s)-\lambda F(X(s))\bigr)\Bigr\|^2\,ds\right]
		\;\le\;
		\frac{\mathbb{E}\left[\|X_0 - x^*\|^2\right]}{2\beta \, t}\;+\;\frac{(\mathfrak{C})^2}{2\beta}.
	\end{equation}
	Since \(x^\ast\) was arbitrary, taking the infimum over all \(x^\ast \in \mathcal{S}\) in \eqref{eq:ergodic-a} gives
	\begin{equation}\label{eq:ergodic-S}
		\mathbb{E}\!\left[  \frac{1}{t}\, \int_0^t \Bigl\|X(s)-P_K\!\bigl(X(s)-\lambda F(X(s))\bigr)\Bigr\|^2\,ds\right]
		\;\le\;
		\frac{\mathbb{E}\bigl(\operatorname{dist}(X_0,\mathcal{S})^{2}\bigr)}{2\beta \, t}\;+\;\frac{(\mathfrak{C})^2}{2\beta}.
	\end{equation}
	Hence, the ergodic residual decreases at rate \(\mathcal{O}\!\left(\frac{1}{t} \right)\), up to the noise level \((\mathfrak{C})^2/(2\beta)\).
	Since \(\Phi_\infty\in L^2([0,+\infty))\), we have
\[
\mathbb{E}\!\left[\int_0^t \operatorname{tr}\bigl(V(s,X(s))\bigr)\,ds\right]
\le \int_0^{+\infty} \Phi_\infty(s)^2\,ds < +\infty.
\]
	Dividing \eqref{eq:ergodic-pre} by \(t\beta\) yields
	\begin{equation}\label{eq:ergodic-b}
		\mathbb{E}\!\left[  \frac{1}{t}\, \int_0^t \Bigl\|X(s)-P_K\!\bigl(X(s)-\lambda F(X(s))\bigr)\Bigr\|^2\,ds\right]
		\;\le\;
		\frac{\mathbb{E}\left[\|X_0 - x^*\|^2\right]}{2 \beta \,t }\;+\;\frac{1}{2 \beta \,t }\int_0^{+\infty}\Phi_\infty(s)^2\,ds.
	\end{equation}
	Taking the infimum over all \(x^\ast \in \mathcal{S}\) in \eqref{eq:ergodic-b} gives
	\begin{equation}\label{eq:ergodic-S2}
		\mathbb{E}\!\left[  \frac{1}{t}\, \int_0^t \Bigl\|X(s)-P_K\!\bigl(X(s)-\lambda F(X(s))\bigr)\Bigr\|^2\,ds\right]
		\;\le\;
		\frac{\mathbb{E}\bigl(\operatorname{dist}(X_0,\mathcal{S})^{2}\bigr)}{2 \beta \,t }\;+\;\frac{1}{2 \beta \,t }\int_0^{+\infty}\Phi_\infty(s)^2\,ds.
	\end{equation}
	This establishes
	\begin{equation}\label{eq:mean-square-bound}
		\mathbb{E}\!\left[  \frac{1}{t}\, \int_0^t \Bigl\|X(s)-P_K\!\bigl(X(s)-\lambda F(X(s))\bigr)\Bigr\|^2\,ds\right]
		= \mathcal{O}\!\left(\frac{1}{t}\right),
		\qquad \text{as } t \to +\infty.
	\end{equation}

		\vspace{-0.4cm}
		\paragraph{}
		\noindent
		\textbf{Proof of (ii)}
	Once again, combining inequality~\ref{eq:r2} from Proposition~\ref{eq:prop401} with~\eqref{eq:4.9}, we derive
	\begin{equation} \label{eq:sigma}
		G(t) 
		\leq G(0) -\eta\, \mathbb{E} \left[ \int_0^t \|X(s) - x^*\|^2 \, ds \right] 
		+ \frac{1}{2} \mathbb{E} \left[ \int_0^t \operatorname{tr}\left(V(s, X(s))\right) \, ds \right],
	\end{equation}
	where the constant \(\eta\) is given by
	\begin{equation} \label{eq:eta_def}
		\eta := \left(1 - \frac{\lambda L^2}{4\mu} \right) 
		\left( \frac{\lambda \mu}{1 + \lambda \mu + \lambda L} \right)^2.
	\end{equation}
	Recalling that \( G(t) = \mathbb{E}[g(t)] \) and using the uniform bound
	\(\|\Phi(t, x)\|_{\mathrm{FB}} \leq \mathfrak{C}\), it follows from~\eqref{eq:sigma} that
	\begin{equation} \label{eq:G_final_bound}
		G(t) \leq G(0) - 2\eta \int_0^t G(s)\, ds + \frac{1}{2} \int_0^t (\mathfrak{C})^2\, ds.
	\end{equation}
	To invoke Lemma~\ref{lem:comparison}, we introduce the auxiliary ordinary differential equation
	\begin{equation} \label{eq:ODE}
		y'(t) = -2\eta y(t) + \frac{(\mathfrak{C})^2}{2}, \quad \text{for all } t > 0,
		\qquad y(0) = \frac{1}{2} \mathbb{E}\left[\|X_0 - x^*\|^2\right].
	\end{equation}
	Solving~\eqref{eq:ODE} via the integrating factor method and applying Lemma~\ref{lem:comparison}, we obtain
	\begin{equation} \label{eq:exponential_bound}
		\mathbb{E}[\|X(t) - x^*\|^2]
		\leq \mathbb{E}\left[\|X_0 - x^*\|^2\right]  e^{-2\eta t}
		+ \frac{(\mathfrak{C})^2}{2\eta},
		\quad \text{for all } t \geq 0.
	\end{equation}
Under the standing assumptions that \(\Phi_\infty\) is nonincreasing with \(\Phi_\infty(t)\to 0\) as
\(t\to+\infty\), and that
\[
0 \le \operatorname{tr}\bigl(V(t,X(t))\bigr) \le \Phi_\infty^2(t),
\]
inequality~\eqref{eq:sigma} reduces to
\begin{equation}\label{eq:G_final_bound_time_dep}
G(t) \le G(0) - 2\eta \int_0^t G(s)\,ds + \frac{1}{2}\int_0^t \Phi_\infty^2(s)\,ds.
\end{equation}
	We now consider the corresponding comparison equation
	\begin{equation} \label{eq:ODE_var_sigma}
		y'(t) = -2\eta y(t) + \frac{\Phi_\infty^2(t)}{2},
		\quad \forall t > 0,
		\qquad y(0) = \frac{1}{2} \mathbb{E}\left[\|X_0 - x^*\|^2\right].
	\end{equation}
	Solving~\eqref{eq:ODE_var_sigma} using the integrating factor method yields
	\begin{equation} \label{eq:y_solution}
		y(t) = y(0) e^{-2\eta t} + e^{-2\eta t} \int_0^t \frac{\Phi_\infty^2(s)}{2} e^{2\eta s} ds.
	\end{equation}
	Applying Lemma~\ref{lem:comparison} to~\eqref{eq:G_final_bound_time_dep} together with~\eqref{eq:y_solution}, we deduce
	\begin{equation} \label{eq:G_comparison_bound}
		G(t) \leq y(0) e^{-2\eta t}
		+ e^{-2\eta t} \int_0^t \frac{\Phi_\infty^2(s)}{2} e^{2\eta s} ds.
	\end{equation}
	Fix \( \theta \in (0, 1) \). Decompose the interval \([0, t]\) as \([0, \theta t)\cup[\theta t, t]\).
On \([0, \theta t]\), we use the estimate \( \Phi_\infty(s) \leq \mathfrak{C} \), while on \([\theta t, t]\) we exploit the bound
\( \Phi_\infty^2(s) \leq \Phi_\infty^2(\theta t) \). Consequently,
\begin{align*}
	G(t)
	&\leq y(0) e^{-2\eta t}
	+ e^{-2\eta t} \left( \int_0^{\theta t} \frac{\Phi_\infty^2(s)}{2} e^{2\eta s} ds
	+ \int_{\theta t}^t \frac{\Phi_\infty^2(s)}{2} e^{2\eta s} ds \right) \\
	&\leq y(0) e^{-2\eta t}
	+ e^{-2\eta t} \left( \frac{(\mathfrak{C})^2}{2} \int_0^{\theta t} e^{2\eta s} ds
	+ \frac{\Phi_\infty^2(\theta t)}{2} \int_{\theta t}^t e^{2\eta s} ds \right) \\
	&\leq y(0) e^{-2\eta t}
	+ \frac{(\mathfrak{C})^2}{4\eta} e^{-2\eta t} e^{2\eta \theta t}
	+ \frac{\Phi_\infty^2(\theta t)}{2} e^{-2\eta t}
	\int_{\theta t}^t e^{2\eta s} ds,
	\quad \forall t \geq 0.
\end{align*}
We finally arrive at the estimate
\begin{equation} \label{eq:time_decay_estimate}
	\mathbb{E}[\|X(t) - x^*\|^2]
	\leq \mathbb{E}\left[\|X_0 - x^*\|^2\right] e^{-2\eta t}
	+ \frac{(\mathfrak{C})^2}{2\eta} e^{-2\eta(1 - \theta)t}
	+ \frac{\Phi_\infty^2(\theta t)}{2\eta},
	\quad \forall t \geq 0.
\end{equation}
	This completes the proof. \hfill\(\square\)
	

		\begin{remark}
			Since every strongly monotone operator \(F\) is, in particular, strongly pseudomonotone, all the almost sure convergence and convergence-in-expectation results established in Theorems~\ref{theorem:4.0.2} and~\ref{thm:expspds} remain valid when \(F\) is strongly monotone. In this setting, the arguments simplify and follow along the same lines as those developed for the strongly pseudomonotone case. Moreover, when the diffusion coefficient decays sufficiently fast or vanishes asymptotically, the stochastic trajectory \(X(t)\) exhibits exponential convergence in expectation toward the solution of the variational inequality~\eqref{eq:vi}. This recovers, in the stochastic framework, the exponential convergence rates obtained in the deterministic setting by Pappalardo and Passacantando~\cite{pappalardo2002}, and can thus be viewed as a stochastic counterpart of their results.
		\end{remark}

		\section{Convergence Analysis of the Stochastic Forward-Backward Dynamical System}\label{sec:MI-setting}
		
		In this section, we investigate the monotone inclusion problem~\eqref{eq:MI} and analyze its
		stochastic counterpart~\eqref{eq:SFBDS}.  
		The variational inequality~\eqref{eq:vi} arises as a particular instance of~\eqref{eq:MI}
		when the maximal monotone operator \(A\) is chosen as the normal cone to the set \(K\),
		\[
		N_{K}(x)
		:= \bigl\{ v \in \mathbb{R}^d : \langle v,\, y - x \rangle \le 0, 
		\quad \text{for all } y \in K \bigr\},
		\]
		see, e.g.,~\cite{bookcombettes}.
		
		The analytical framework developed in the previous sections for variational inequalities
		does not directly extend to the general monotone inclusion setting~\eqref{eq:MI}.
		While the sum of a monotone operator and a (strongly) monotone operator remains
		(strongly) monotone, such stability properties fail for pseudo\-monotone and
		strongly pseudo\-monotone operators.
		For instance,
		\[
		A(x_1,x_2) := (x_1^2 + x_2^2)\,(-x_2, x_1)^{\top}
		\]
		is pseudo\-monotone, yet the perturbed operator \(A + \varepsilon I\) is not monotone
		for any \(\varepsilon > 0\); see~\cite{tam2008}, Counterexample~2.1.
		As a consequence, the classical maximal monotone operator theory cannot be employed
		under pseudo\-monotonicity assumptions.
		
		Nevertheless, under genuine monotonicity assumptions, a Lyapunov-based analysis remains
		feasible.  
		Specifically, under Assumption~\eqref{ass:H1}, we establish almost sure convergence and
		exponential convergence in expectation of the trajectory \(X(t)\) to an element
		\(x^{*}\) of the solution set
		\[
		\mathcal{M}
		:= \operatorname{zer}(F + A)
		= \bigl\{ x \in \mathbb{R}^d : 0 \in F(x) + A(x) \bigr\}.
		\]
		The structural condition imposed in Assumption~\eqref{ass:H1} is weaker than the
		requirements adopted in~\cite{maulen-soto2024} for the analysis of stochastic monotone
		inclusion dynamics.
		
		\begin{remark}
			Assumption~\eqref{ass:H1} guarantees that the solution set \(\mathcal{M}\) is nonempty.
			Indeed, the operator \(F : \mathbb{R}^d \to \mathbb{R}^d\) is monotone and continuous,
			and hence maximally monotone; see~\cite[Corollary~20.28]{bookcombettes}.
			Since \(A : \mathbb{R}^d \rightrightarrows \mathbb{R}^d\) is maximal monotone with full
			domain, their sum \(F + A\) is also maximally monotone
			\cite[Corollary~25.5]{bookcombettes}.
			Moreover, the strong monotonicity of \(F + A\) implies that its zero set is a singleton
			\cite[Corollary~23.37]{bookcombettes}, and therefore \(\mathcal{M} = \{x^{*}\}\).
		\end{remark}
		Under Assumption~\eqref{ass:H1} on the operators \(F\) and \(A\), together with the
		conditions on the diffusion coefficient \(\Phi(t,X(t))\) specified in
		Assumption~\eqref{ass:H2}, we first establish the well-posedness of the stochastic
		forward-backward dynamical system~\eqref{eq:SFBDS} by invoking the general existence
		result Theorem~\ref{eq:exitencetheorem}.  
		The almost sure convergence and convergence-rate estimates are then obtained by
		Lyapunov arguments and comparison techniques analogous to those developed earlier for
		the stochastic projected dynamical system.

		\subsection{Existence and Uniqueness of the Stochastic Forward-Backward Dynamical System}\label{sec:exist-uniq}
		The existence and uniqueness of a solution to the system~\eqref{eq:SFBDS} in the space \(S_d^q\) have been established in this subsection by applying the general existence and uniqueness theorem~\ref{eq:exitencetheorem}.
		\begin{theorem} \label{thm:EU}
			Under Assumptions \eqref{ass:H1}, \eqref{ass:H2}, 
			and for \(X_0 \in L^q(\Omega; \mathbb{R}^d)\) with \(q \ge 2\), 
			the stochastic differential equation \eqref{eq:SFBDS} admits a unique global strong solution 
			\(X \in S_d^q\).
		\end{theorem}
		
		\begin{proof}
			We rewrite \eqref{eq:SFBDS} in the standard SDE form
			\[
			dX(t) = b(t,X(t))\,dt + \sigma(t,X(t))\,dW(t),
			\]
			with
			\[
			b(t,X(t)) := J_{\lambda A}(X(t)-\lambda F(X(t))) - X(t),
			\qquad
			\sigma(t,X(t)) := \Phi(t,X(t)).
			\]
			Since the resolvent \(J_{\lambda A}\) is everywhere defined and nonexpansive,
			the drift satisfies \(b(t,0)=J_{\lambda A}(0-\lambda F(0))\), hence
			\[
			\sup_{t\in[0,T]}\|b(t,0)\|<\infty.
			\]
			By Assumption~\eqref{ass:H2}, the diffusion coefficient also satisfies
			\[
			\sup_{t\in[0,T]}\|\sigma(t,0)\|_{\mathrm{FB}}<\infty,
			\]
			so the linear growth condition of Theorem~\ref{eq:exitencetheorem} holds.

			Moreover, by the nonexpansiveness of \(J_{\lambda A}\) and the \(L\)-Lipschitz
			continuity of \(F\),
			\[
			\|b(t,X(t))-b(t,Y(t))\|
			\le (2+\lambda L)\|X(t)-Y(t)\|,
			\]
			and combining this with Assumption~\eqref{ass:H2} yields
			\[
			\|b(t,X(t))-b(t,Y(t))\|
			+
			\|\sigma(t,X(t))-\sigma(t,Y(t))\|_{\mathrm{FB}}
			\le (2+\lambda L+C_\Phi)\|X(t)-Y(t)\|.
			\]
			Thus, both the drift and diffusion are globally Lipschitz.
			
			Therefore, all the hypotheses of Theorem~\ref{eq:exitencetheorem} are satisfied,
			and \eqref{eq:SFBDS} admits a unique global strong solution
			\(X\in S_d^\nu\).
		\end{proof}
		
		\subsection{Almost Sure Convergence of the Trajectories of the Stochastic Forward-Backward Dynamical System}
		
		To establish the almost sure convergence theorem and the convergence rates in expectation, we require an analogue of Proposition~\ref{eq:prop401} for the monotone inclusion setting. For this purpose, we derive the following inequalities for the resolvent operator and for any \(x^{*} \in \mathcal{M}\). 
		\begin{proposition}\label{thm:resolvent-contraction}
			Let \(A:\mathbb{R}^d\rightrightarrows \mathbb{R}^d\) be a maximal monotone operator, and let 
			\(F:\mathbb{R}^d \to \mathbb{R}^d\) be a monotone and \(L\)-Lipschitz continuous mapping for some \(L > 0\). Suppose further that the sum \(A + F\) is \(\mu\)-strongly monotone with constant \(\mu > 0\), and let \(x^* \in \mathcal{M}\) denote the unique solution.
			For every \(\lambda > 0\), define the resolvent-type operator
			\[
			T_\lambda(x) := J_{\lambda A}(x - \lambda F(x)).
			\]
			Then, the following hold:
			\begin{enumerate}[label=(\roman*)]
				\item For any \(\alpha >0\) and  \(x \in \mathbb{R}^d\), we have
				\[
				\frac{1}{\lambda} \langle x - T_\lambda(x),\, x - x^* \rangle 
				\ge 
				\left( \frac{1}{\lambda} - \frac{1}{2\alpha} \right) \|x - T_\lambda(x)\|^2 
				+ \left( \mu - \frac{L^2\alpha}{2} \right) \|T_\lambda(x) - x^*\|^2.
				\]
				
				\item Choose \(\alpha > 0\) such that  \(\alpha \le \tfrac{2\mu}{L^2}\), and \(\lambda \leq 2\alpha\), then the following inequality holds:
				\[
				\langle x - T_\lambda(x),\, x - x^* \rangle 
				\ge 
				\left(1 - \frac{\lambda}{2\alpha} \right) \|x - T_\lambda(x)\|^2.
				\]
				
				\item 
				As a consequence, for all \(x \in \mathbb{R}^d\) and every  \(\alpha < \tfrac{2\mu}{L^2}\), and \(\lambda < 2\alpha\),, the following error bound is valid:
				\[
				\left(1 - \frac{\lambda}{2\alpha} \right) \|x - T_\lambda(x)\|
				\le \|x - x^*\| 
				\le \left( \frac{2}{\lambda(2\mu - \alpha L^2)} + 2 \right) \|x - T_\lambda(x)\|.
				\]
			\end{enumerate}
		\end{proposition}
		\vspace{-0.4cm}
		\paragraph{}
		\noindent
		\textbf{Proof of (i)}
		By the definition of the resolvent, we have
		\[
		x - \lambda F(x) \in (I + \lambda A)\big(T_\lambda(x)\big),
		\]
		which is equivalent to
		\[
		\frac{1}{\lambda}(x - T_\lambda(x)) - F(x) \in A(T_\lambda(x)).
		\]
		Adding \(F(T_\lambda(x))\) to both sides gives
		\[
		\frac{1}{\lambda}(x - T_\lambda(x)) - F(x) + F(T_\lambda(x)) \in (A + F)(T_\lambda(x)).
		\]
		Since \(x^*\) solves \(0 \in (A + F)(x^*)\) and \(A + F\) is \(\mu\)-strongly monotone, it follows that
		\begin{equation}\label{eq:strong-monotonicity}
			\left\langle T_\lambda(x) - x^*,\, \frac{1}{\lambda}(x - T_\lambda(x)) - F(x) + F(T_\lambda(x)) \right\rangle
			\ge \mu\, \|T_\lambda(x) - x^*\|^2.
		\end{equation}
		We now analyze the inner product term on the left-hand side of \eqref{eq:strong-monotonicity}. Expanding it yields:
		\begin{equation}\label{eq:basic-ineq}
			\mu\, \|T_\lambda(x) - x^*\|^2 
			\le  \frac{1}{\lambda} \langle x - T_\lambda(x),\, T_\lambda(x) - x^* \rangle 
			+ \langle  F(T_\lambda(x))-F(x),\, T_\lambda(x) - x^* \rangle.
		\end{equation}
		We estimate first and second  term of right hand side   of \eqref{eq:basic-ineq} separately. First, the term
		\[
		\langle x - T_\lambda(x),\, T_\lambda(x) - x^* \rangle
		\]
		can be written as:
		\begin{align}
			\langle x - T_\lambda(x),\, T_\lambda(x) - x^* \rangle
			&= \langle x - T_\lambda(x),\, x - x^* \rangle - \|x - T_\lambda(x)\|^2.
			\label{eq:inner-prod-decomp}
		\end{align}
		Next, we estimate the second term in \eqref{eq:basic-ineq}. Since \(F\) is \(L\)-Lipschitz continuous, we have
		\begin{align}
			\langle F(T_\lambda(x)) - F(x),\, T_\lambda(x) - x^* \rangle
			&\le \|F(T_\lambda(x)) - F(x)\| \cdot \|T_\lambda(x) - x^*\| \notag \\
			&\le L\, \|x - T_\lambda(x)\| \cdot \|T_\lambda(x) - x^*\|.
			\label{eq:cauchy-schwarz}
		\end{align}
		Applying Young's inequality \(ab \le \frac{a^2}{2\alpha} + \frac{\alpha b^2}{2}\) for any \(\alpha > 0\), it follows from \eqref{eq:cauchy-schwarz} that
		\begin{equation}\label{eq:young}
			\langle F(T_\lambda(x)) - F(x),\, T_\lambda(x) - x^* \rangle
			\le \frac{1}{2\alpha} \|x - T_\lambda(x)\|^2 + \frac{\alpha L^2}{2} \|T_\lambda(x) - x^*\|^2.
		\end{equation}
		Substituting \eqref{eq:inner-prod-decomp} and \eqref{eq:young} into \eqref{eq:basic-ineq}, we obtain:
		\begin{align}
			\mu \|T_\lambda(x) - x^*\|^2 
			&\le \frac{1}{\lambda} \langle x - T_\lambda(x),\, x - x^* \rangle 
			- \frac{1}{\lambda} \|x - T_\lambda(x)\|^2 \notag \\
			&\quad + \frac{1}{2\alpha} \|x - T_\lambda(x)\|^2 
			+ \frac{\alpha L^2}{2} \|T_\lambda(x) - x^*\|^2. \notag
		\end{align}
		Reorganizing terms, we arrive at the inequality
		\begin{equation}\label{eq:key-final}
			\frac{1}{\lambda} \langle x - T_\lambda(x),\, x - x^* \rangle 
			\ge 
			\left( \frac{1}{\lambda} - \frac{1}{2\alpha} \right) \|x - T_\lambda(x)\|^2 
			+ \left( \mu - \frac{\alpha L^2}{2} \right) \|T_\lambda(x) - x^*\|^2.
		\end{equation}
		This completes the derivation of the basic contraction inequality and concludes the  the proof of (i).
		\vspace{-0.4cm}
		\paragraph{}
		\noindent
		\textbf{Proof of (ii)}
		Choose a parameter \(\alpha > 0\) such that   
		\begin{equation}\label{eq:alpha-condition}
			\alpha \le \tfrac{2\mu}{L^2}, \quad \text{and} \quad \lambda \leq 2\alpha.
		\end{equation}
		Under this choice, we have
		\begin{equation}\label{eq:mu-bound}
			\mu - \frac{\alpha L^2}{2} \ge 0 \quad \text{and} \quad 	\left( \frac{1}{\lambda} - \frac{1}{2\alpha} \right) \ge 0.
		\end{equation}
		Therefore by dropping the second term of right hand side of  \eqref{eq:key-final}, we arrive the following expression
		
		\begin{equation}\label{eq:lower-bound-T}
			\langle x - T_\lambda(x),\, x - x^* \rangle 
			\ge \left(1 - \frac{\lambda}{2\alpha} \right) \|x - T_\lambda(x)\|^2.
		\end{equation}
		This complete  proving the  inequality (ii).
		
		\vspace{-0.4cm}
		\paragraph{}
		\noindent
		\textbf{Proof of (iii)}
		Now applying the Cauchy–Schwarz inequality to the left-hand side of \eqref{eq:lower-bound-T}, we obtain
		\begin{equation}\label{eq:upper-bound-x}
			\left(1 - \frac{\lambda}{2\alpha} \right) \|x - T_\lambda(x)\| 
			\le \|x - x^*\|.
		\end{equation}
		To derive an error estimate, observe the identity
		\[
		\|T_\lambda(x) - x^*\|^2 
		= \|T_\lambda(x) - x\|^2 + \|x - x^*\|^2 - 2 \langle x - T_\lambda(x),\, x - x^* \rangle.
		\]
		Substituting this into inequality \eqref{eq:key-final}, and rearranging, we obtain:
		\begin{align} \label{eq:long-bound}
			\left(\frac{1}{\lambda} - \frac{1}{2\alpha} + \mu - \frac{\alpha L^2}{2}\right) \|x-T_\lambda(x)\|^2
			+ \left(\mu - \frac{\alpha L^2}{2}\right) \|x - x^*\|^2
			&\le \left( \frac{1}{\lambda} + 2\left(\mu - \frac{\alpha L^2}{2}\right) \right) \langle x - T_\lambda(x),\, x - x^* \rangle.
		\end{align}
		Now, under the assumptions \(0 < \alpha < \frac{2\mu}{L^2}\) and \(\lambda < 2\alpha\), we clearly have:
		\[
		\left(\frac{1}{\lambda} - \frac{1}{2\alpha} + \mu - \frac{\alpha L^2}{2}\right) > 0, \quad 
		\left( \frac{1}{\lambda} + 2\left(\mu - \frac{\alpha L^2}{2}\right) \right) > 0.
		\]
		Hence, by dropping the first term and using the Cauchy–Schwarz inequality on the right-hand side of \eqref{eq:long-bound}, we obtain:
		\begin{equation}\label{eq:final-bound-mu}
			\left(\mu - \frac{\alpha L^2}{2}\right) \|x - x^*\|^2
			\le \left( \frac{1}{\lambda} + 2\left(\mu - \frac{\alpha L^2}{2}\right) \right) \|x - T_\lambda(x)\| \cdot \|x - x^*\|.
		\end{equation}
		This yields the bound
		\begin{equation}\label{eq:upper-x-via-residual}
			\|x - x^*\| \le \left( \frac{2}{\lambda(2\mu - \alpha L^2)} + 2 \right) \|x - T_\lambda(x)\|.
		\end{equation}
		Hence by combining \eqref{eq:upper-bound-x} and \eqref{eq:upper-x-via-residual}
		we  completes the proof of inequality (iii). 
		
		\hfill \(\square\)
		

		We now establish the almost sure convergence of the stochastic dynamical system \eqref{eq:SFBDS} under the strong monotonicity of \(A+F\). The proof relies on the resolvent contraction estimate in Proposition~\ref{thm:resolvent-contraction}, together with the Lyapunov and martingale arguments used in Theorem~\ref{theorem:4.0.2}.
		
		\begin{theorem}\label{thm:AS-conv}
			Under Assumptions~\eqref{ass:H1} and~\eqref{ass:H2}, consider the stochastic dynamical system~\eqref{eq:SFBDS}. Let \(X_0 \in L^q(\Omega; \mathbb{R}^d)\) with \(q \ge 2\), and let \(X(t)\) denote the unique global strong solution in \(S_d^q\) guaranteed by Theorem~\ref{thm:EU}. Assume further that
			\[
			\Phi_\infty(t) := \sup_{x \in \mathbb{R}^d} \|\Phi(t,x)\|_{\mathrm{FB}}
			\in L^2([0,+\infty)),
			\]
			and choose \(\alpha > 0\) such that \(\alpha < \tfrac{2\mu}{L^2}\) and \(\lambda < 2\alpha\). Then these properties hold:
			\begin{enumerate}[label=(\roman*)]
				\item
				\[
				\mathbb{E}\!\left[\sup_{t \ge 0} \|X(t)\|^q \right] < +\infty.
				\]
				
				\item
				For every \(x^* \in \mathcal{M}\), the limit \(
				\lim_{t \to +\infty} \|X(t) - x^*\| \) exists almost surely, and furthermore
				\[
				\sup_{t \ge 0} \|X(t)\| < +\infty \quad \text{almost surely.}
				\]
				\item
				\[
				\displaystyle
				\lim_{t \to +\infty}
				\bigl\|X(t) - J_{\lambda A}\bigl(X(t) - \lambda F(X(t))\bigr)\bigr\| = 0 \quad \text{almost surely.}
				\]
				
				\item
				There exists an \(\mathcal{M}\)-valued random variable \(X^*\) such that
				\[
				\displaystyle
				\lim_{t \to +\infty} X(t) = X^* \quad  \text{almost surely.}
				\]
			\end{enumerate}
		\end{theorem}
		
		\vspace{-0.4cm}
		\paragraph{}
		\noindent
		\textbf{Proof of (i)}  
		Let \(x^* \in \mathcal{M}\) be arbitrary, and consider the Lyapunov (or anchor) function
		\[
		\psi(x) := \frac{1}{2}\|x - x^*\|^2 .
		\]
		Applying It\^o’s formula to the process \(t \mapsto \psi(X(t))\), we obtain
		\begin{align} \label{eq:resolventAtUtMt}
			\psi(X(t))
			&= \psi(X_0)
			+ \underbrace{\frac{1}{2} \int_0^t \operatorname{tr}\!\left(V(s,X(s))\right)\,ds}_{A_t}
			- \underbrace{\int_0^t \Big\langle X(s) - J_{\lambda A}\!\big(X(s)-\lambda F(X(s))\big),\,X(s)-x^*\Big\rangle ds}_{U_t} \notag \\
			&\qquad
			+ \underbrace{\int_0^t \Big\langle \Phi^\top(s,X(s))(X(s)-x^*),\, dW(s)\Big\rangle}_{N_t},
		\end{align}
		where \(V(t,x):=\Phi(t,x)\Phi(t,x)^\top\).
		
		By item~(ii) of Proposition~\ref{thm:resolvent-contraction}, and under the step-size conditions
		\[
		\alpha < \frac{2\mu}{L^2},
		\qquad
		\lambda < 2\alpha ,
		\]
		the integrand in \(U_t\) is nonnegative, and therefore
		\[
		U_t \ge 0.
		\]
		From the assumption
		\[
		0 \le \operatorname{tr}(V(s,X(s))) \le \Phi_\infty^2(s),
		\qquad
		\Phi_\infty \in L^2([0,+\infty)), 
		\]
		and applying the standard inequality
		\[
		(a+b+c)^{q/2}
		\le 3^{(q-2)/2}\left( a^{q/2} + b^{q/2} + c^{q/2} \right),
		\]
		to the decomposition of \(\psi(X(t))\) above, we obtain
		\begin{align} \label{eq:resolvent-nu-bound}
			\|X(t)-x^*\|^q
			&\le 
			3^{(q-2)/2}
			\left(
			\|X_0-x^*\|^q
			+
			\left(\int_0^{+\infty}\Phi_\infty^2(s)\,ds\right)^{q/2}
			+
			2^{q/2}|N_t|^{q/2}
			\right).
		\end{align}
		Fix \(T>0\). Taking the supremum over \(t\in[0,T]\) and then the expectation gives
		\begin{align} \label{eq:sup-resolvent}
			\mathbb{E}\Big[\sup_{t\in[0,T]}\|X(t)-x^*\|^q \Big]
			&\le
			3^{(q-2)/2}
			\mathbb{E}\!\left(
			\|X_0-x^*\|^q
			+
			\left(\int_0^{+\infty}\Phi_\infty^2(s)\,ds\right)^{q/2}
			+
			2^{q/2}\sup_{t\in[0,T]}|N_t|^{q/2}
			\right).
		\end{align}
		Using the Burkholder-Davis-Gundy inequality (Proposition~\ref{eq:prop238}) with \(p=q/2\),
		and applying Young’s inequality to the mixed term, we get
		\begin{align} \label{eq:final-sup-ineq-res}
			\mathbb{E}\left[ \sup_{t \in [0,T]} \| X(t) - x^* \|^q \right]
			&\le
			k_1 \, \mathbb{E} \| X_0 - x^* \|^q
			+ (k_1 + k_2)\left( \int_0^{+\infty} \Phi_\infty^2(s) \, ds \right)^{q/2}.
		\end{align}
		Here, \(k_1 := 2 \cdot 3^{\frac{q - 2}{2}}\) and
		\(k_2 := 4 \cdot 6^{q - 2} \, C_{q /2}^{2}\).
		
		Since the right-hand side of \eqref{eq:final-sup-ineq-res} is independent of \(T\),
		applying Fatou’s lemma yields
		\[
		\mathbb{E}\left[\sup_{t \ge 0} \|X(t)-x^*\|^q \right] < +\infty,
		\]
		which implies
		\[
		\mathbb{E}\left[\sup_{t \ge 0} \|X(t)\|^q \right] < +\infty.
		\]
		This proves assertion~(i).
		%

		\vspace{-0.4cm}
		\paragraph{}
		\noindent
		\textbf{Proof of (ii)} 
		From part~(i) with $q=2$, and under the condition
		\[
		\Phi_\infty(t):=\sup_{x\in\mathbb{R}^d}\|\Phi(t,x)\|_{\mathrm{FB}}\in L^2([0,+\infty)),
		\]
		the martingale term $N_t$ in~\eqref{eq:resolventAtUtMt} is square-integrable, and the drift term
		$A_t:=\tfrac12\int_0^t \operatorname{tr}(V(s,X(s)))\,ds$ satisfies
		$\lim_{t\to+\infty}A_t<+\infty$ almost surely.
		Applying Theorem~\ref{eq:theorem2310} to~\eqref{eq:resolventAtUtMt} yields
		\begin{equation}\label{eq:U-integrable-short}
			\int_0^{+\infty}
			\big\langle X(s)-J_{\lambda A}(X(s)-\lambda F(X(s))),\,X(s)-x^*\big\rangle ds
			<+\infty,
			\quad \text{almost surely.}
		\end{equation}
		Consequently, for each $x^*\in\mathcal{M}$, there exists a set
		$\Omega_{x^*}\subseteq\Omega$ with $\mathbb{P}(\Omega_{x^*})=1$ such that
		\[
		\lim_{t\to+\infty}\|X(\omega,t)-x^*\| \quad \text{exists for all } \omega\in\Omega_{x^*}.
		\]
		Since $\mathbb{R}^d$ is separable, let $\{z_k\}_{k\in\mathbb{N}}\subseteq\mathcal{M}$
		be a countable dense subset and define
		\[
		\widetilde{\Omega}:=\bigcap_{k\in\mathbb{N}}\Omega_{z_k},
		\qquad
		\mathbb{P}(\widetilde{\Omega})=1.
		\]
		Fix $x^*\in\mathcal{M}$ and choose $z_k\to x^*$. For $\omega\in\widetilde{\Omega}$,
		the limit $\theta_k(\omega):=\lim_{t\to+\infty}\|X(\omega,t)-z_k\|$ exist and are finite.
		By the triangle inequality,
		\[
		|\theta_k(\omega)-\|z_k-x^*\||
		\le
		\liminf_{t\to+\infty}\|X(\omega,t)-x^*\|
		\le
		\limsup_{t\to+\infty}\|X(\omega,t)-x^*\|
		\le
		\theta_k(\omega)+\|z_k-x^*\|.
		\]
		Letting $k\to\infty$ yields
		\[
		\lim_{t\to+\infty}\|X(\omega,t)-x^*\|
		=
		\lim_{k\to+\infty}\theta_k(\omega),
		\quad \forall\,\omega\in\widetilde{\Omega}.
		\]
		Moreover, there exists $\Omega_{\mathrm{cont}}\subseteq\Omega$ with
		$\mathbb{P}(\Omega_{\mathrm{cont}})=1$ such that $t\mapsto X(t,\omega)$ is continuous
		for all $\omega\in\Omega_{\mathrm{cont}}$.
		Hence, for $\omega\in\widetilde{\Omega}\cap\Omega_{\mathrm{cont}}$, the existence of the
		limit implies that there exists $T(\omega)>0$ such that
		\[
		\|X(\omega,t)\|\le 1+\|x^*\|+\lim_{t\to+\infty}\|X(\omega,t)-x^*\|,
		\quad \forall\, t\ge T(\omega).
		\]
       The continuity of \(X(\omega,\cdot)\) on \([0,T(\omega)]\) implies that
		\[
		\sup_{t\ge0}\|X(\omega,t)\|<+\infty,
		\quad \forall\,\omega\in\widetilde{\Omega}\cap\Omega_{\mathrm{cont}}.
		\]
		This proves the almost sure uniform boundedness of the trajectories.

		\vspace{-0.4cm}
		\paragraph{}
		\noindent
		\textbf{Proof of (iii)} 
		Let
		\[
		M_t := \int_0^t \Phi(s,X(s))\,dW(s).
		\]
		By It\^o’s isometry,
		\[
		\mathbb{E}|M_t|^2
		=
		\mathbb{E}\!\int_0^t \|\Phi(s,X(s))\|_{\mathrm{FB}}^2\,ds
		\le
		\mathbb{E}\!\int_0^{+\infty}\Phi_\infty^2(s)\,ds
		<+\infty,
		\quad \forall t\ge0,
		\]
		where $\Phi_\infty(t):=\sup_{x\in\mathbb{R}^d}\|\Phi(t,x)\|_{\mathrm{FB}}\in L^2([0,+\infty))$.
		Hence, by Theorem~\ref{thm:A3-Doob}, there exists an $\mathcal{F}_\infty$-measurable random variable
		$M_\infty\in L^2(\Omega)$ and a set $\Omega_M\in\mathcal{F}$ with $\mathbb{P}(\Omega_M)=1$ such that
		$M_t(\omega)\to M_\infty(\omega)$ for all $\omega\in\Omega_M$.
		
		Moreover, choosing $\alpha<2\mu/L^2$ and $\lambda<2\alpha$, Proposition~\ref{thm:resolvent-contraction}(ii)
		together with~\eqref{eq:U-integrable-short} yields the existence of
		$\Omega_R\in\mathcal{F}$, $\mathbb{P}(\Omega_R)=1$, such that
		\begin{equation}\label{eq:L2_resolvent_short}
			\|X(\omega,\cdot)-J_{\lambda A}(X(\omega,\cdot)-\lambda F(X(\omega,\cdot)))\|
			\in L^2([0,+\infty)), \quad \forall \omega\in\Omega_R.
		\end{equation}
		Define
		\[
		\Omega_{\mathrm{conv}}
		:=
		\widetilde{\Omega}\cap\Omega_{\mathrm{cont}}\cap\Omega_R\cap\Omega_M,
		\qquad
		\mathbb{P}(\Omega_{\mathrm{conv}})=1,
		\]
		and, for $\omega\in\Omega_{\mathrm{conv}}$, set
		\[
		r_\omega(t)
		:=
		\|X(\omega,t)-J_{\lambda A}(X(\omega,t)-\lambda F(X(\omega,t)))\|,
		\quad t\ge0.
		\]
		By~\eqref{eq:L2_resolvent_short}, $r_\omega\in L^2([0,+\infty))$, which implies
		\begin{equation}\label{eq:liminf_zero_short}
			\liminf_{t\to+\infty} r_\omega(t)=0.
		\end{equation}
		Arguing by contradiction, suppose that one can find  \(\omega_0 \in \Omega_{\mathrm{conv}}\) for which 
        \[
        \limsup_{t \to +\infty} r_{\omega_0}(t) > 0.
        \]
		Then, by Lemma~\ref{lem:2.3.10}, there exist $\delta>0$ and a sequence
		$(t_k)_{k\in\mathbb{N}}$ with $t_k\to+\infty$, $t_{k+1}-t_k>1$, and
		$r_{\omega_0}(t_k)>\delta$.
		Using the convergence of $M_t(\omega_0)$ and the square integrability of $r_{\omega_0}$,
		one shows that there exists $\varepsilon>0$ and $k_0$ such that
		\[
		\|X(\omega_0,t)-X(\omega_0,t_k)\|^2\le\varepsilon,
		\quad
		\forall t\in[t_k,t_k+\varepsilon/2], \ k\ge k_0.
		\]
		Since $J_{\lambda A}$ is firmly nonexpansive and $F$ is $L$-Lipschitz, the mapping
		$x\mapsto x-J_{\lambda A}(x-\lambda F(x))$ is $(2+\lambda L)$-Lipschitz, which implies
		$r_{\omega_0}(t)\ge\delta/2$ on $[t_k,t_k+\varepsilon/2]$ for all $k\ge k_0$.
		As these intervals are disjoint, this contradicts $r_{\omega_0}\in L^2([0,+\infty))$.
		Therefore,
		\begin{equation}\label{eq:limsup_zero_short}
			\limsup_{t\to+\infty} r_\omega(t)=0,
			\quad \forall \omega\in\Omega_{\mathrm{conv}}.
		\end{equation}
		Combining~\eqref{eq:liminf_zero_short} and~\eqref{eq:limsup_zero_short} yields
		\[
		\lim_{t\to+\infty} r_\omega(t)=0,
		\quad \forall \omega\in\Omega_{\mathrm{conv}},
		\]
		or equivalently,
		\begin{equation}\label{eq:final_convergence_res}
			\lim_{t\to+\infty}
			\|J_{\lambda A}(X(t)-\lambda F(X(t)))-X(t)\|=0
			\quad \text{almost surely.}
		\end{equation}

		\vspace{-0.5cm}
		\paragraph{}
		\noindent
		\textbf{Proof of (iv)} Let \(\omega \in \Omega_{\mathrm{conv}}\) be arbitrary. Since the trajectory \(X(\omega, \cdot)\) is continuous and bounded, there exists a sequence \((t_k)_{k \in \mathbb{N}} \subset [0, +\infty)\), with \(t_k \to +\infty\), such that
		\[
		X(\omega, t_k) \to \widetilde{X}(\omega).
		\]
		We now show that \(\widetilde{X}(\omega) \in \mathcal{M}\).
		From the almost sure convergence result established in \eqref{eq:final_convergence_res}, we know
		\begin{equation} \label{eq:res_lim_zero}
			\lim_{t \to +\infty} \left\| J_{\lambda A}(X(\omega,t) - \lambda F(X(\omega,t))) - X(\omega,t) \right\| = 0.
		\end{equation}
		By the continuity of both \(F\) and \(J_{\lambda A}\), and the convergence \(X(\omega, t_k) \to \widetilde{X}(\omega)\), we deduce
		\[
		\left\| J_{\lambda A}(X(\omega, t_k) - \lambda F(X(\omega, t_k))) - X(\omega, t_k) \right\| \to 0,
		\]
		and hence,
		\[
		\left\| J_{\lambda A}(\widetilde{X}(\omega) - \lambda F(\widetilde{X}(\omega))) - \widetilde{X}(\omega) \right\| = 0.
		\]
		This implies
		\begin{equation} \label{eq:res_fixed_point}
			\widetilde{X}(\omega) = J_{\lambda A}(\widetilde{X}(\omega) - \lambda F(\widetilde{X}(\omega)))
			\quad \Rightarrow \quad 0 \in F(\widetilde{X}(\omega)) + A(\widetilde{X}(\omega)),
		\end{equation}
		i.e., \(\widetilde{X}(\omega) \in \mathcal{M}\).
		Now, since every weak cluster point of \(X(\omega, \cdot)\) lies in \(\mathcal{M}\), and the limit
		\[
		\lim_{t \to +\infty} \|X(\omega,t) - z\| \quad \text{exists for all } z \in \mathcal{M},
		\]
		by Opial's Lemma~\ref{lem:opial}, we conclude that
		\begin{equation} \label{eq:res_strong_conv}
			\lim_{t \to +\infty} X(\omega, t) = X^*(\omega), \quad \text{for some } X^*(\omega) \in \mathcal{M}.
		\end{equation}
		Define the random variable
		\[
		X^*(\omega) := \lim_{t \to +\infty} X(\omega, t), \quad \omega \in \Omega_{\mathrm{conv}}.
		\]
		Since \(\mathbb{P}(\Omega_{\mathrm{conv}}) = 1\), we conclude
		\begin{equation} \label{eq:res_as_conv}
			X(t) \to X^* \quad \text{almost surely}, \quad \text{with } X^* \in \mathcal{M}.
		\end{equation}
		This completes the proof.
		
		\hfill \(\square\)

		
		\subsection{Convergence Rates in Expectation for the Stochastic Forward-Backward Dynamics}\label{sec:expoSFBDS}
		We now turn to quantitative bounds for the stochastic forward–backward
		dynamical system~\eqref{eq:SFBDS}.  
		While Theorem~\ref{thm:AS-conv} provides almost sure convergence under mild
		assumptions, it does not describe the rate at which trajectories approach the
		solution in expectation.  
		The next result establishes explicit ergodic and nonergodic convergence rates and
		shows how the noise level and the parameter \(\lambda\) affect the decay behavior of the system. The proof relies on a Lyapunov argument combined with the contractive
		properties of the resolvent \(J_{\lambda A}\) and a Grönwall-type estimate, that is Lemma \ref{lem:comparison}.
		
		\begin{theorem} \label{thm:expSFBDS}
			Consider the resolvent based stochastic system \eqref{eq:SFBDS} under Assumptions \eqref{ass:H1} and \eqref{ass:H2} as in Theorem~\ref{thm:AS-conv}. 
			Assume moreover that    \(\lambda < 2\alpha\) with \(0<\alpha < \tfrac{2\mu}{L^2}\), \(x^* \in \mathcal{M}\)\, \(X_0\in L^2(\Omega;\mathbb{R}^d)\), and \(X_0\) is \(\mathcal{F}_0\)-measurable.
			Define
			\[
			\beta:=	\left(1 - \frac{\lambda}{2\alpha} \right),
			\qquad
			\eta
			:=	 \left(1 - \frac{\lambda}{2\alpha}\right)
			\left(\frac{\lambda\bigl(2\mu - \alpha L^{2}\bigr)}{2 + 2\lambda\bigl(2\mu - \alpha L^{2}\bigr)}\right)^{2}.
			\]
			Then the following holds for the trajectory \(X\in S_d^2\) of \eqref{eq:SFBDS}~\rm{:}
			\begin{enumerate}[label=(\roman*)]
				\item If \(\mathfrak{C}>0\) and \(\|\Phi(t,x)\|_{\mathrm{FB}}\le \mathfrak{C}\) for all \(t\ge0\), \(x\in\mathbb{R}^d\), then
				\[
				\mathbb{E}\!\left[\frac{1}{t}\!\int_0^t \big\|X(s)-J_{\lambda A}\!\big(X(s)-\lambda F(X(s))\big)\big\|^2\,ds\right]
				\;\le\; \frac{\mathbb{E}\big[\mathrm{dist}(X_0,\mathcal{M})^2\big]}{2\beta\,t}\;+\;\frac{(\mathfrak{C})^2}{2\beta}.
				\]
				Moreover, if \(\Phi_\infty(t):=\sup_{x\in\mathbb{R}^d}\|\Phi(t,x)\|_{\mathrm{FB}}\in L^2([0,+\infty))\), then
				\[
				\mathbb{E}\!\left[\frac{1}{t}\!\int_0^t \big\|X(s)-J_{\lambda A}\!\big(X(s)-\lambda F(X(s))\big)\big\|^2\,ds\right]
				=\mathcal{O}\!\left(\frac{1}{t}\right)\quad\text{as }t\to+\infty.
				\]
				
				\item If \(\mathfrak{C}>0\) and \(\|\Phi(t,x)\|_{\mathrm{FB}}\le \mathfrak{C}\) for all \(t\ge0\), \(x\in\mathbb{R}^d\), then
				\[
				\mathbb{E}\big[\|X(t)-x^*\|^2\big]
				\;\le\; \mathbb{E}\big[\|X_0-x^*\|^2\big]\,e^{-2\eta t}\;+\;\frac{(\mathfrak{C})^2}{2\eta},
				\quad \text{for all } t \geq 0.
				\]
				If, in addition, \(\Phi_\infty(t):=\sup_{x}\|\Phi(t,x)\|_{\mathrm{FB}}\) is nonincreasing and vanishes at infinity, then for every \(\theta\in(0,1)\), we have
\[
\mathbb{E}\big[\|X(t)-x^*\|^2\big]
\;\le\; \mathbb{E}\big[\|X_0-x^*\|^2\big]\,e^{-2\eta t}
\;+\;\frac{(\mathfrak{C})^2}{2\eta}\,e^{-\eta(1-\theta)t}
\;+\; \frac{\Phi_\infty^2(\theta t)}{2\eta},
\quad \text{for all } t \geq 0.
\]
			\end{enumerate}
		\end{theorem}
		
		\vspace{-0.5cm}
		\paragraph{}
		\noindent
		\textbf{Proof of (i)}
		Let $\psi(X(t)):=\tfrac12\|X(t)-x^*\|^2$ and define $G(t):=\mathbb{E}[\psi(X(t))]$. Set \( V(t,x) := \Phi(t,x)\,\Phi(t,x)^{\top} \).
		Replacing the projection by the resolvent in Proposition~\ref{prop:4.0.1} yields
		\begin{equation}\label{eq:G_diff_res_short}
			G(t)
			=
			G(0)
			-
			\mathbb{E}\!\left[\int_0^t
			\big\langle X(s)-J_{\lambda A}(X(s)-\lambda F(X(s))),\,X(s)-x^*\big\rangle ds\right]
			+
			\frac12\mathbb{E}\!\left[\int_0^t\operatorname{tr}(V(s,X(s)))\,ds\right].
		\end{equation}
		By Proposition~\ref{thm:resolvent-contraction}(ii),
		\[
		\big\langle X-J_{\lambda A}(X-\lambda F(X)),\,X-x^*\big\rangle
		\ge
		\Bigl(1-\frac{\lambda}{2\alpha}\Bigr)
		\|X-J_{\lambda A}(X-\lambda F(X))\|^2,
		\]
		we obtain
		\begin{align}
			G(t) 
			&\le  G(0) -	\left(1 - \frac{\lambda}{2\alpha} \right)\,
			\mathbb{E}\!\left[ \int_0^t \Big\| X(s) - J_{\lambda A}\!\big(X(s) - \lambda F(X(s)) \big) \Big\|^2 ds \right] \notag\\
			&\quad + \frac{1}{2} \mathbb{E} \!\left[ \int_0^t \operatorname{tr}\big(V(s, X(s))\big) ds \right].
			\label{eq:4.9_res}
		\end{align}
		Hence, from \eqref{eq:4.9_res}, using that \(G(t) \geq 0\) and defining \(\beta := 1 - \frac{\lambda}{2\alpha} > 0\), we arrive at
		\begin{equation}\label{eq:ergodic-core_res}
			\beta\,
			\mathbb{E}\!\left[\int_0^t
			\|X(s)-J_{\lambda A}(X(s)-\lambda F(X(s)))\|^2 ds\right]
			\le
			G(0)
			+
			\frac12\mathbb{E}\!\left[\int_0^t\operatorname{tr}(V(s,X(s)))\,ds\right].
		\end{equation}
		Since $\|\Phi(t,x)\|_{\mathrm{FB}} \le \mathfrak{C}$ for all $t \ge 0$ and $x \in \mathbb{R}^d$, it follows that
        \[
        \mathbb{E}\!\left[\int_0^t \operatorname{tr}\bigl(V(s,X(s))\bigr)\,ds\right]
        =\mathbb{E}\!\left[\int_0^t \|\Phi(s,X(s))\|_{\mathrm{FB}}^2\,ds\right] \le \mathfrak{C}^2\, t.
        \]
		Dividing \eqref{eq:ergodic-core_res} by $t\beta$ and taking the infimum over
		$x^*\in\mathcal{M}$ gives
		\begin{equation}\label{eq:ergodic-rate-a_res}
			\mathbb{E}\!\left[\frac1t\int_0^t
			\|X(s)-J_{\lambda A}(X(s)-\lambda F(X(s)))\|^2 ds\right]
			\le
			\frac{\mathbb{E}[\operatorname{dist}(X_0,\mathcal{M})^2]}{2\beta\,t}
			+
			\frac{(\mathfrak{C})^2}{2\beta}.
		\end{equation}
		If $\Phi_\infty(t):=\sup_{x}\|\Phi(t,x)\|_{\mathrm{FB}}\in L^2([0,+\infty))$, then
		\[
		\mathbb{E}\!\left[\int_0^t\operatorname{tr}(V(s,X(s)))\,ds\right]
		\le
		\int_0^{+\infty}\Phi_\infty(s)^2\,ds<+\infty.
		\]
		Dividing \eqref{eq:ergodic-core_res} by $t\beta$ and minimizing over
		$x^*\in\mathcal{M}$ yields
		\begin{equation}\label{eq:ergodic-rate-b_res}
			\mathbb{E}\!\left[\frac1t\int_0^t
			\|X(s)-J_{\lambda A}(X(s)-\lambda F(X(s)))\|^2 ds\right]
			\le
			\frac{\mathbb{E}[\operatorname{dist}(X_0,\mathcal{M})^2]}{2\beta\,t}
			+
			\frac{1}{2\beta\,t}\int_0^{+\infty}\Phi_\infty(s)^2\,ds.
		\end{equation}
		Consequently,
		\[
		\mathbb{E}\!\left[\frac1t\int_0^t
		\|X(s)-J_{\lambda A}(X(s)-\lambda F(X(s)))\|^2 ds\right]
		=
		\mathcal{O}\!\left(\frac1t\right),
		\qquad t\to+\infty.
		\]
		
		\vspace{-0.4cm}
		\paragraph{}
		\noindent
		\textbf{Proof of (ii)}
		Using Proposition~\ref{thm:resolvent-contraction}\,(iii), we obtain
		\begin{equation}\label{eq:res-r2_short}
			\left(\frac{\lambda(2\mu-\alpha L^{2})}{2+2\lambda(2\mu-\alpha L^{2})}\right)^{2}
			\|x-x^*\|^{2}
			\;\le\;
			\|x-J_{\lambda A}(x-\lambda F(x))\|^{2}.
		\end{equation}
		Combining this with~\eqref{eq:4.9_res} yields
		\begin{equation}\label{eq:sigma_res_short}
			G(t)
			\le
			G(0)
			-\eta\,\mathbb{E}\!\left[\int_0^t\|X(s)-x^*\|^2\,ds\right]
			+\frac12\,\mathbb{E}\!\left[\int_0^t\operatorname{tr}(V(s,X(s)))\,ds\right],
		\end{equation}
		where
		\[
		\eta
		:=
		\left(1-\frac{\lambda}{2\alpha}\right)
		\left(\frac{\lambda(2\mu-\alpha L^{2})}{2+2\lambda(2\mu-\alpha L^{2})}\right)^{2}.
		\]
		Since $G(t)=\tfrac12\,\mathbb{E}\|X(t)-x^*\|^2$ and
		$\|\Phi(t,x)\|_{\mathrm{FB}}\le\mathfrak{C}$, we obtain
		\begin{equation}\label{eq:G_final_bound_short}
			G(t)
			\le
			G(0)
			-2\eta\int_0^t G(s)\,ds
			+\frac{(\mathfrak{C})^2}{2}\,t.
		\end{equation}
		Consider the comparison ODE
		\[
		y'(t)=-2\eta y(t)+\frac{(\mathfrak{C})^2}{2},
		\qquad
		y(0)=\tfrac12\,\mathbb{E}\|X_0-x^*\|^2.
		\]
		Solving explicitly and applying Lemma~\ref{lem:comparison} gives
		\begin{equation}\label{eq:exp_bound_short}
			\mathbb{E}\|X(t)-x^*\|^2
			\le
			\mathbb{E}\|X_0-x^*\|^2\,e^{-2\eta t}
			+\frac{(\mathfrak{C})^2}{2\eta},
			\qquad \forall t\ge0.
		\end{equation}
		Since $\Phi_\infty$ is nonincreasing with $\Phi_\infty(t)\to0$ and
		$0\le\operatorname{tr}(V(t,X(t)))\le\Phi^{2}_\infty(t)$. Then
		\begin{equation}\label{eq:G_time_short}
			G(t)
			\le
			G(0)
			-2\eta\int_0^t G(s)\,ds
			+\frac12\int_0^t\Phi^{2}_\infty(s)\,ds.
		\end{equation}
		Consider the time-dependent comparison equation
		\[
		y'(t)=-2\eta y(t)+\frac{\Phi^{2}_\infty(t)}{2},
		\qquad
		y(0)=\tfrac12\,\mathbb{E}\|X_0-x^*\|^2,
		\]
		whose solution is
		\[
		y(t)
		=
		y(0)e^{-2\eta t}
		+
		e^{-2\eta t}\int_0^t\frac{\Phi^{2}_\infty(s)}{2}\,e^{2\eta s}\,ds.
		\]
		By Lemma~\ref{lem:comparison}, $G(t)\le y(t)$. Fix $\theta\in(0,1)$ and split the
integral at $\theta t$. Using boundedness and monotonicity of $\Phi_\infty$ yields
\begin{equation}\label{eq:time_decay_short}
	\mathbb{E}\|X(t)-x^*\|^2
	\le
	\mathbb{E}\|X_0-x^*\|^2\,e^{-2\eta t}
	+\frac{(\mathfrak{C})^2}{2\eta}\,e^{-2\eta(1-\theta)t}
	+\frac{\Phi_\infty^2(\theta t)}{2\eta},
	\quad \text{for all } t \geq 0.
\end{equation}
		This completes the resolvent-based proof of \textbf{(ii)}.
		
		\hfill \(\square\)
		
		\begin{remark}
			The above estimates elucidate the influence of stochastic perturbations on the long–time behavior of~\eqref{eq:SFBDS}.  
			Item~(i) shows that the averaged residual
			\[
			\|X(t)-J_{\lambda A}(X(t)-\lambda F(X(t)))\|
			\]
			decays at the classical rate $\mathcal{O}(t^{-1})$, which coincides with the rate obtained for the deterministic forward–backward flow, provided that the diffusion intensity is square integrable in time.  
			Item~(ii) establishes exponential mean–square convergence up to a residual noise level of order $(\mathfrak{C})^2/\eta$, and further shows that the convergence becomes fully exponential whenever the noise intensity vanishes asymptotically.  
			Overall, these bounds demonstrate the robustness of the resolvent dynamics under persistent stochastic perturbations and recover the deterministic convergence behavior in the small–noise regime.
		\end{remark}
		
		\begin{remark}
			Suppose that $F$ is monotone and $L$-Lipschitz continuous, and that $A$ is maximal monotone. Then the sum $F+A$ is strongly monotone whenever at least one of the operators $F$ or $A$ is strongly monotone.  
			This situation is covered by Assumption~\eqref{ass:H1}. However, the converse implication does not hold in general, as illustrated in Example~\ref{ex:SFBDS}.  
			Under this stronger monotonicity assumption, the convergence results of Theorem~\ref{thm:AS-conv} and Theorem~\ref{thm:expSFBDS} apply directly.
		\end{remark}
		
		\begin{remark}
			We emphasize that Theorems~\ref{thm:AS-conv} and~\ref{thm:expSFBDS} do not require the operator $F$ to be cocoercive, in contrast to the assumptions imposed in~\cite{maulen-soto2024}.  
			As a consequence, our results extend those of~\cite{maulen-soto2024} to a broader class of monotone inclusion problems.  
			Moreover, the present analysis can be viewed as a stochastic generalization of the deterministic forward–backward dynamical system studied by Boţ and Csetnek~\cite{bot2018}.
		\end{remark}
		
		Having established existence, uniqueness, and quantitative convergence properties
		for the stochastic projected system \eqref{eq:spds} and forward–backward systems~\eqref{eq:SFBDS}, we now illustrate how
		these results apply to concrete optimization models \eqref{eq:constr-opt} and \eqref{eq:composite-opt}.  
		
		\section{Applications to Optimization Problems}\label{sec:application}
		
		This section illustrates how the general framework developed in this paper applies
		naturally to two important classes of optimization problems.
		Both settings admit reformulations as variational inequalities or monotone inclusions
		and can therefore be analyzed using the stochastic dynamical systems introduced earlier.
		We first consider constrained minimization of strongly pseudoconvex functions, followed
		by composite minimization problems involving a smooth and a nonsmooth convex term.
		
		\subsection{Application to Strongly Pseudoconvex Constrained Optimization}
		
		We consider the constrained optimization problem
		\begin{equation}\tag{OP1}
			\min_{x \in K} h(x),
		\end{equation}
		where $h : \mathbb{R}^d \to \mathbb{R}$ is a differentiable, strongly pseudoconvex function
		and its gradient $\nabla h$ is $L$-Lipschitz continuous.
		
		Recall that a differentiable function $h$ is said to be $\mu$-strongly pseudoconvex if
		there exists $\mu>0$ such that
		\[
		\langle \nabla h(x),\, y - x \rangle \ge 0
		\;\Rightarrow\;
		\langle \nabla h(y),\, y - x \rangle \ge \mu \|y - x\|^2,
		\qquad \forall\, x,y \in K.
		\]
		We refer to \cite{karamaradian1990} for background on generalized convexity.
		Under this assumption, problem (OP1) is equivalent to the variational inequality
		\eqref{eq:vi} with $F = \nabla h$.
		Moreover, strong pseudoconvexity implies strong pseudomonotonicity of the associated
		operator and guarantees uniqueness of the solution.
		
		In many practical applications, particularly in large-scale machine learning and data-driven
		optimization, the exact evaluation of $\nabla h(x)$ may be infeasible or available only
		through noisy observations.
		This motivates the use of a stochastic projected gradient flow.
		As a specialization of the general stochastic dynamical system~\eqref{eq:spds}, we obtain
		the stochastic projected gradient system
		\begin{equation}\tag{SPGS}\label{eq:spgs}
			\left\{
			\begin{aligned}
				dX(t)
				&= \bigl(P_K(X(t) - \lambda \nabla h(X(t))) - X(t)\bigr)\,dt
				+ \Phi(t,X(t))\, dW(t), \qquad t>0,\\[4pt]
				x(0) &= X_0,
			\end{aligned}
			\right.
		\end{equation}
		defined on a complete filtered probability space
		$(\Omega,\mathcal{F},(\mathcal{F}_t)_{t\ge0},\mathbb{P})$.
		matrix-valued diffusion field and $W$ is an $(\mathcal{F}_t)_{t\ge0}$-adapted
		$m$-dimensional Brownian motion. This system is a stochastic counterpart of the deterministic dynamical system~\eqref{eq:Proj grad dyna} studied in~\cite{antipin1994, bolte2003}.
		
		As a direct consequence of the general theory developed in this paper,
		Theorem~\ref{theorem:4.0.2} ensures almost sure stability of the stochastic system
		\eqref{eq:spgs}.
		Under the strong pseudoconvexity of $h$, the Lipschitz continuity of $\nabla h$, and the
		diffusion conditions stated in Assumption~\eqref{ass:H2}, the trajectory $X(t)$ converges
		almost surely to the unique minimizer $x^{*}$ of~\eqref{eq:constr-opt}.
		In addition, the optimality residual
		\[
		\|P_K(X(t)-\lambda \nabla h(X(t))) - X(t)\|
		\]
		vanishes asymptotically along the flow.
		
		Furthermore, Theorem~\ref{thm:expspds} provides quantitative convergence estimates.
		Specifically, the averaged optimality residual decays at the rate $\mathcal{O}(1/t)$
		in expectation, and the process converges exponentially fast in mean square up to a
		noise-dependent steady state.
		If the diffusion intensity $\Phi_\infty(t)$ decreases to zero, full exponential
		convergence of $\mathbb{E}\|X(t)-x^{*}\|^{2}$ is recovered.
		Altogether, these results yield a complete stochastic convergence theory for the
		projected gradient flow~\eqref{eq:spgs} associated with problem~\eqref{eq:constr-opt}.
		
		\subsection{Application to Composite Minimization}
		
		We next consider the composite optimization problem
\begin{equation}\tag{OP2}
	\min_{x \in \mathbb{R}^{d}} \, h(x) + g(x),
\end{equation}
where \(h : \mathbb{R}^{d} \to \mathbb{R}\) is a convex and continuously differentiable function with \(L\)-Lipschitz continuous gradient, and \(g : \mathbb{R}^{d} \to (-\infty,+\infty]\) is a proper, lower semicontinuous, and convex function.

We assume that the composite objective \(h+g\) is \(\mu\)-strongly convex, that is, the mapping
\[
x \mapsto h(x) + g(x) - \frac{\mu}{2}\|x\|^2
\]
is convex.

Problems of this form arise in a wide range of applications, including signal and image processing, machine learning, and regularized statistical estimation; see, for instance, \cite{combettes2011, ochs2025, vuong2021, chambolle2016, booksra} and Example~\ref{ex:l1-signal}, which illustrates sparse signal recovery via \(\ell^{1}\)-regularization.
		
		The first-order optimality condition for~\eqref{eq:composite-opt} can be written as the
		monotone inclusion
		\[
		0 \in \nabla h(x) + \partial g(x),
		\]
		where $\partial g$ denotes the convex subdifferential of $g$.
		Thus, solving~\eqref{eq:composite-opt} is equivalent to finding a zero of the maximal
		monotone operator $\nabla h + \partial g$.
		Strong convexity of $h+g$ implies that this operator is $\mu$-strongly monotone and that
		the solution set consists of a unique point $x^{*}$.
		
		In stochastic environments, the gradient $\nabla h(x)$ may again be accessible only
		through noisy evaluations or sampling.
		This leads naturally to a stochastic proximal gradient flow.
		As a specialization of the general resolvent-based system~\eqref{eq:SFBDS}, we obtain
		the stochastic proximal gradient dynamical system
		\begin{equation}\tag{SProxGDS}\label{eq:sproxgds}
			\left\{
			\begin{aligned}
				dX(t)
				&= \bigl( \operatorname{Prox}_{\lambda g}( X(t) - \lambda \nabla h(X(t)) )
				- X(t) \bigr)\, dt
				+ \Phi(t,X(t))\, dW(t), \\[4pt]
				x(0) &= X_0 ,
			\end{aligned}
			\right.
		\end{equation}
		where $\operatorname{Prox}_{\lambda g} := (I + \lambda \partial g)^{-1}$ denotes the
		proximal operator of $g$ (see, e.g.,~\cite{bookcombettes}).
		The system is defined on a complete filtered probability space
		$(\Omega,\mathcal{F},(\mathcal{F}_t)_{t\ge0},\mathbb{P})$, with diffusion field
		$\Phi : \mathbb{R}_+ \times \mathbb{R}^d \to \mathbb{R}^{d\times m}$ and
		$(\mathcal{F}_t)_{t\ge0}$-adapted $m$-dimensional Brownian motion $W$.
		
		As a consequence of the general analysis of stochastic resolvent systems,
		Theorem~\ref{thm:EU} ensures existence and uniqueness of the solution trajectory to
		\eqref{eq:sproxgds}.
		Moreover, under the strong monotonicity of $\nabla h + \partial g$ and the diffusion
		conditions stated in Assumption~\eqref{ass:H2}, Theorem~\ref{thm:AS-conv} guarantees that
		the trajectory $X(t)$ converges almost surely to the unique minimizer $x^{*}$ of
		\eqref{eq:composite-opt}.
		
		Finally, Theorem~\ref{thm:expSFBDS} provides quantitative convergence estimates.
		The averaged resolvent residual decays at the rate $\mathcal{O}(1/t)$ in expectation,
		and the mean-square error $\mathbb{E}\|X(t)-x^{*}\|^{2}$ converges exponentially fast up to
		a noise-dependent steady state.
		When the diffusion amplitude $\Phi_\infty(t)$ decays to zero, full exponential
		convergence is recovered.
		Taken together, these results yield a complete stochastic convergence theory for the
		resolvent-based flow~\eqref{eq:sproxgds} associated with the composite optimization
		problem~\eqref{eq:composite-opt}.

		\section{Examples and Numerical Illustrations}
\label{sec:simulation}

In this section, we present two numerical examples. The first example
corresponds to the variational inequality~\eqref{eq:vi}, while the second
relates to the monotone inclusion problem~\eqref{eq:MI}, together with
their associated stochastic dynamical systems~\eqref{eq:spds}
and~\eqref{eq:SFBDS}. These examples are designed to illustrate the
theoretical results established in Theorems~\ref{theorem:4.0.2}
and~\ref{thm:AS-conv}. All numerical simulations are implemented in
\textsc{MATLAB}.

\begin{example}\label{ex:spds}
Let the operator \(F:\mathbb{R}\to\mathbb{R}\) be defined by
\[
F(x) := (e^{-x^{2}}+0.2)\,x .
\]
Then \(F\) is globally Lipschitz continuous and strongly
pseudo-monotone, but not monotone.
\vspace{-0.5cm}
\paragraph{Lipschitz continuity.} 
The derivative of \(F\) is given by
\[
F'(x)=e^{-x^{2}}(1-2x^{2})+0.2.
\]
Using the estimate
\[
|F'(x)| \le e^{-x^{2}}(1+2x^{2}) +0.2,
\]
and noting that the function \(e^{-x^{2}}(1+2x^{2})\) attains its maximum
value \(2e^{-1/2}\approx 1.21306\) at \(x=\pm 1/\sqrt{2}\), we obtain the
global Lipschitz constant \(L=1.41306\).
\vspace{-0.5cm}
\paragraph{Failure of monotonicity.}
Monotonicity requires that
\((F(y)-F(x))(y-x)\ge 0\) for all \(x,y\in\mathbb{R}\).
Taking \(x=1\) and \(y=1.1\), we compute
\[
F(1)\approx 0.5679,\qquad
F(1.1)\approx 0.4543,
\]
which yields
\[
(F(1.1)-F(1))(1.1-1)\approx -0.01136 <0.
\]
Thus, \(F\) is not monotone, and consequently not strongly monotone.
\vspace{-0.5cm}
\paragraph{Strong pseudo-monotonicity.}
Assume that \(F(x)(y-x)\ge 0\). Since
\(F(x)=(e^{-x^{2}}+0.2)x\) and \(e^{-x^{2}}+0.2\ge 0.2\), this assumption
implies \(x(y-x)\ge 0\). Observing that
\[
F(y)(y-x)=(e^{-y^{2}}+0.2)\big[(y-x)^{2}+x(y-x)\big],
\]
and using \(x(y-x)\ge 0\), we obtain
\[
F(y)(y-x)\ge (e^{-y^{2}}+0.2)(y-x)^{2}\ge 0.2\,|y-x|^{2}.
\]
Hence, \(F\) is \(\mu\)-strongly pseudo-monotone with \(\mu=0.2\).
\end{example}

It is straightforward to verify that \(x^{*}=0\) is the unique solution
of the variational inequality~\eqref{eq:vi} when
\(K=[-5,5]\) and \(F(x)=(e^{-x^{2}}+0.2)x\).
We now consider the stochastic dynamical system~\eqref{eq:spds}
with the stochastic process \(X(t)\) and drift term
\(F(X(t))=(e^{-X(t)^{2}}+0.2)X(t)\).

\begin{figure}[htbp]
			\centering
			\includegraphics[width=0.9\textwidth]{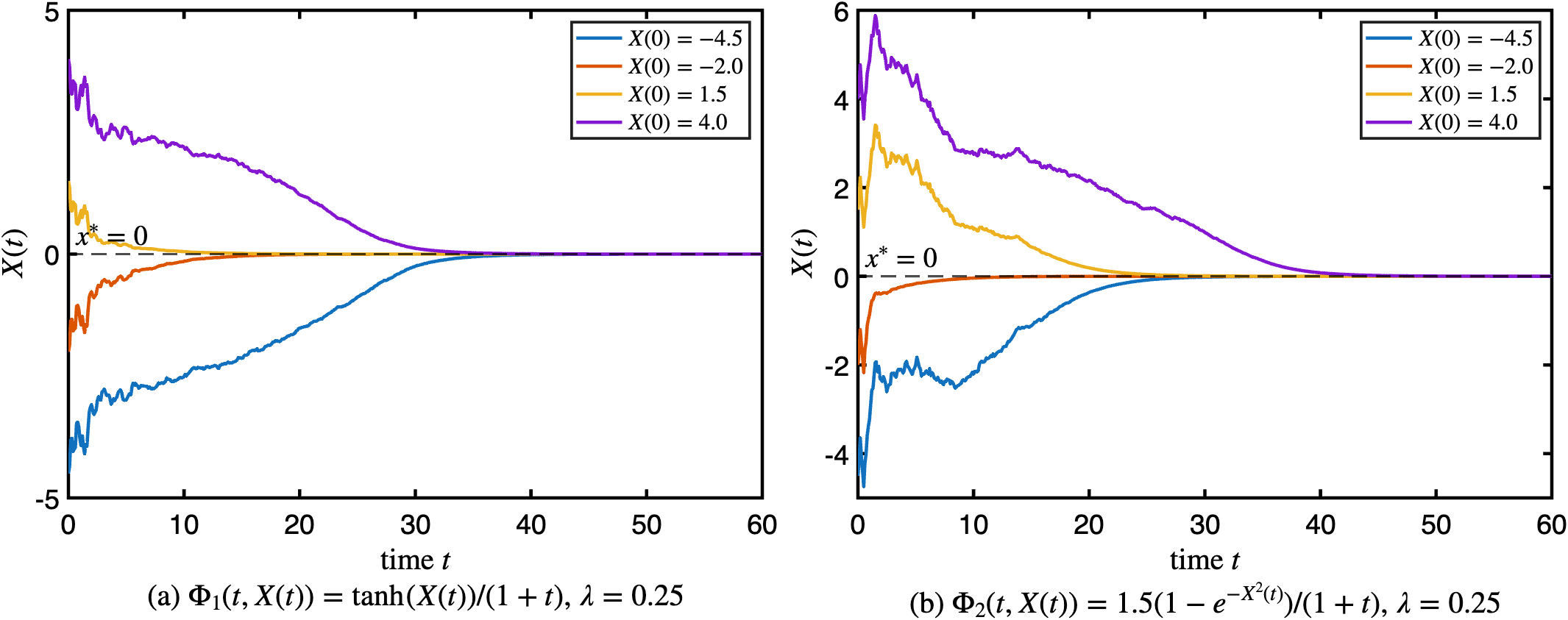}
			\includegraphics[width=0.9\textwidth]{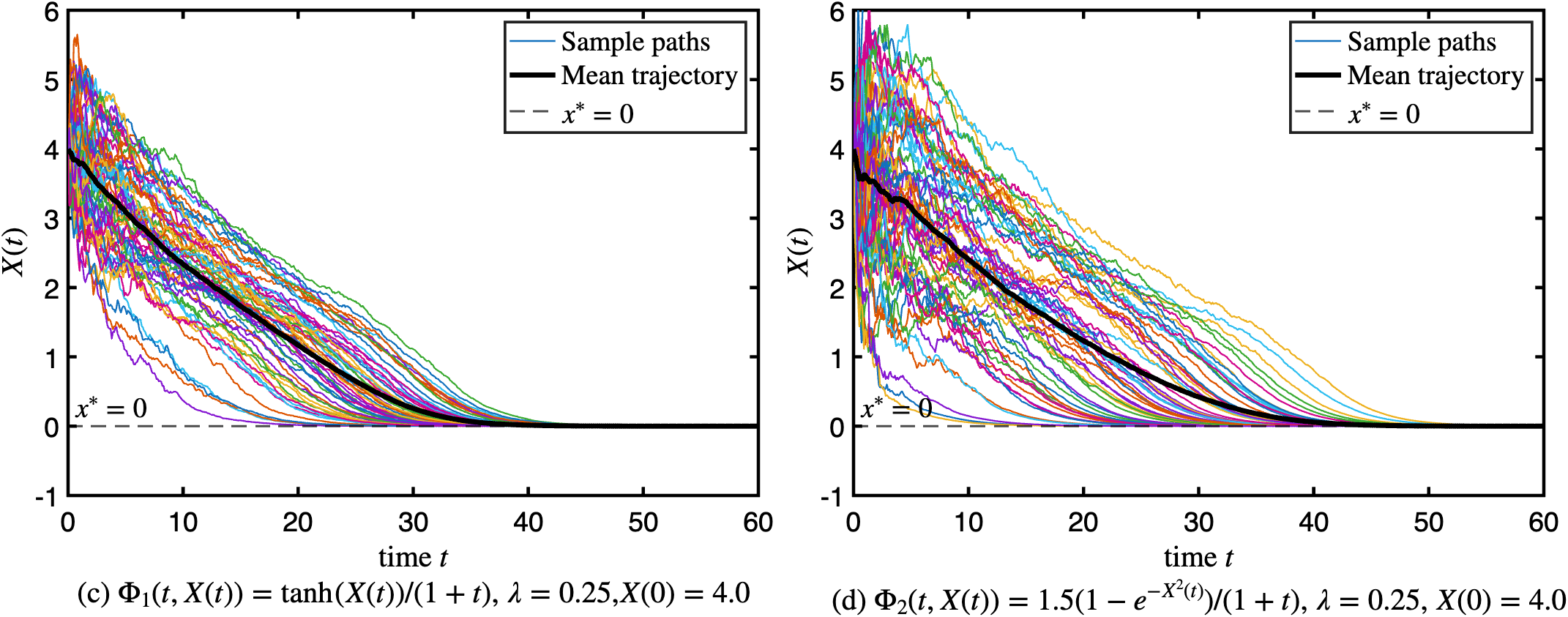}
			\caption{Simulation of \eqref{eq:spds} under two state-dependent noise structures, corresponding to Example~\ref{ex:spds}.}
			\label{fig:spds-f2}
		\end{figure}

By applying Theorem~\ref{theorem:4.0.2} with
\(\lambda\in(0,0.40)\) and
\(\Phi_\infty(t):=\|\Phi(t)\|_{\mathrm{F}}=\frac{1}{1+t}\in L^{2}(\mathbb{R}_{+})\),
we conclude that the trajectory solution \(X(t)\) converges almost surely
to an \(\mathcal{S}\)-valued random variable.
\vspace{-0.3cm}
\paragraph{Illustration of Figures~1 and~2.}
Figures~\ref{fig:spds-f1} and~\ref{fig:spds-f2} illustrate the trajectory
behaviour of the stochastic dynamical system~\eqref{eq:spds}
corresponding to Example~\ref{ex:spds}.
In Figure~\ref{fig:spds-f1}, we consider a purely time-dependent noise of
the form \(\Phi(t)=\frac{1}{1+t}\), whereas
Figure~\ref{fig:spds-f2} corresponds to combined time- and
state-dependent noise structures given by
\(\Phi_1(t,X(t))=\frac{\tanh(X(t))}{1+t}\) and
\(\Phi_2(t,X(t))=\frac{1.5\,(1-e^{-X^{2}(t)})}{1+t}\).

We first focus on the case of time-dependent noise.
Figure~\ref{fig:spds-f1}(a) shows sample trajectories starting from four
different initial conditions
\(X(0)\in\{-4.5,-2.0,1.5,4.0\}\), all of which converge to the unique
solution \(x^*=0\).
Figure~\ref{fig:spds-f1}(b) displays the corresponding projection
residuals
\(\|P_K(X(t)-\lambda F(X(t)))-X(t)\|\), which decay to zero, confirming
the asymptotic feasibility of the dynamics.
In both Figures~\ref{fig:spds-f1}(a) and~\ref{fig:spds-f1}(b), the
stepsize is fixed at \(\lambda=0.25\).

Figure~\ref{fig:spds-f1}(c) illustrates the influence of the stepsize
parameter on convergence, where trajectories are simulated for
\(\lambda\in\{0.13,0.19,0.25,0.39\}\) with the fixed initial condition
\(X(0)=4.0\).
As expected, smaller values of \(\lambda\) result in slower convergence.
Finally, Figure~\ref{fig:spds-f1}(d) presents multiple sample paths
together with their empirical mean for \(\lambda=0.25\) and
\(X(0)=4.0\), demonstrating convergence of both individual realizations
and the mean trajectory to \(x^*=0\).

We next consider the case of combined time- and state-dependent noise.
Figures~\ref{fig:spds-f2}(a) and~\ref{fig:spds-f2}(b) correspond to the
noise structures \(\Phi_1\) and \(\Phi_2\), respectively, and show
trajectories starting from the initial conditions
\(X(0)\in\{-4.5,-2.0,1.5,4.0\}\) with \(\lambda=0.25\).
In both cases, the simulated trajectories are consistent with the
theoretical predictions and converge to the solution \(x^*=0\).
Figures~\ref{fig:spds-f2}(c) and~\ref{fig:spds-f2}(d) display multiple
sample paths and their empirical mean for the fixed initial condition
\(X(0)=4.0\), further illustrating convergence to \(x^*=0\).
%

        \begin{example}\label{ex:SFBDS}
			Let \(A,F:\mathbb{R}^2\to\mathbb{R}^2\) be linear operators defined by
			\[
			A(x)=Mx,
			\qquad
			M=\begin{pmatrix}2&0\\[2pt]0&0\end{pmatrix},
			\qquad
			F(x)=Nx,
			\qquad
			N=\begin{pmatrix}0&-1\\[2pt]1&1\end{pmatrix}.
			\]
			Then \(A\) is monotone but not strongly monotone, and \(F\) is monotone and
			\(L\)-Lipschitz continuous; however, \(F\) is neither cocoercive nor strongly
			monotone. Nevertheless, the sum \(A+F\) is \(1\)-strongly monotone.
			\vspace{-0.5cm}
			\paragraph{Properties of \(A\).}
			The matrix \(M\) is symmetric and positive semidefinite; hence, the operator \(A\) is monotone (and therefore maximal monotone in finite dimensions). However, \(A\) is not strongly monotone. Indeed, taking \(x=(1,0)\) and \(y=(0,0)\), we obtain \(\langle Ax-Ay, x-y \rangle = 0,\) while \(\|x-y\|=1\). This violates the defining inequality of strong monotonicity, and therefore \(A\) fails to be strongly monotone.
	           \noindent
			\paragraph{Properties of \(F\).}
			The symmetric part of the matrix \(N\) is positive semidefinite, which shows that the operator \(F\) is monotone. Since \(F\) is linear, it is also globally Lipschitz continuous.
			Moreover, taking \(x=(1,0)\) and \(y=(0,0)\) yields \(\langle F(x)-F(y), x-y \rangle = 0,\) while \(\|x-y\|^{2}=1\) and \(\|F(x)-F(y)\|^{2}=1\). This shows that \(F\) is neither cocoercive nor strongly monotone.
			
			\vspace{-0.5cm}
			\paragraph{Strong monotonicity of the sum \(A+F\).}
			For \(x\in\mathbb{R}^2\), we have \((A+F)(x)=(M+N)x\). The symmetric part of \(M+N\)
			satisfies \(\frac{(M+N)+(M+N)^\top}{2}
			=
			\begin{pmatrix}2&0\\[2pt]0&1\end{pmatrix}\succ 0.\)
			Therefore, the operator \(A+F\) is \(\mu\)-strongly monotone with
			\(\mu
			=
			\lambda_{\min}\!\left(
			\frac{(M+N)+(M+N)^\top}{2}
			\right)
			=1.\)
			\vspace{-0.5cm}
			\paragraph{Lipschitz constant of \(F\).}
			Since \(F(x)=Nx\) is linear, its exact Lipschitz constant is given by
			\(L=\|N\|_{2}\), where \(\|\cdot\|_{2}\) denotes the spectral norm.
			Equivalently, \(	L^{2}=\lambda_{\max}(N^{\top}N),\)
			which yields \(	L=\sqrt{\frac{3+\sqrt{5}}{2}} \approx 1.6180.\)
			\vspace{-0.5cm}
			\paragraph{Step-size range.}
			With \(\mu=1\) and \(L^{2}=\frac{3+\sqrt{5}}{2}\), the admissible bound \(\alpha < \frac{2\mu}{L^{2}}
			\approx 0.7639\) is obtained. If, in addition, \(\lambda < 2\alpha\), then \(	0<\lambda <  1.5279.\)
		\end{example}
		
\begin{figure}[htbp]
			\centering
			\includegraphics[width=0.9\textwidth]{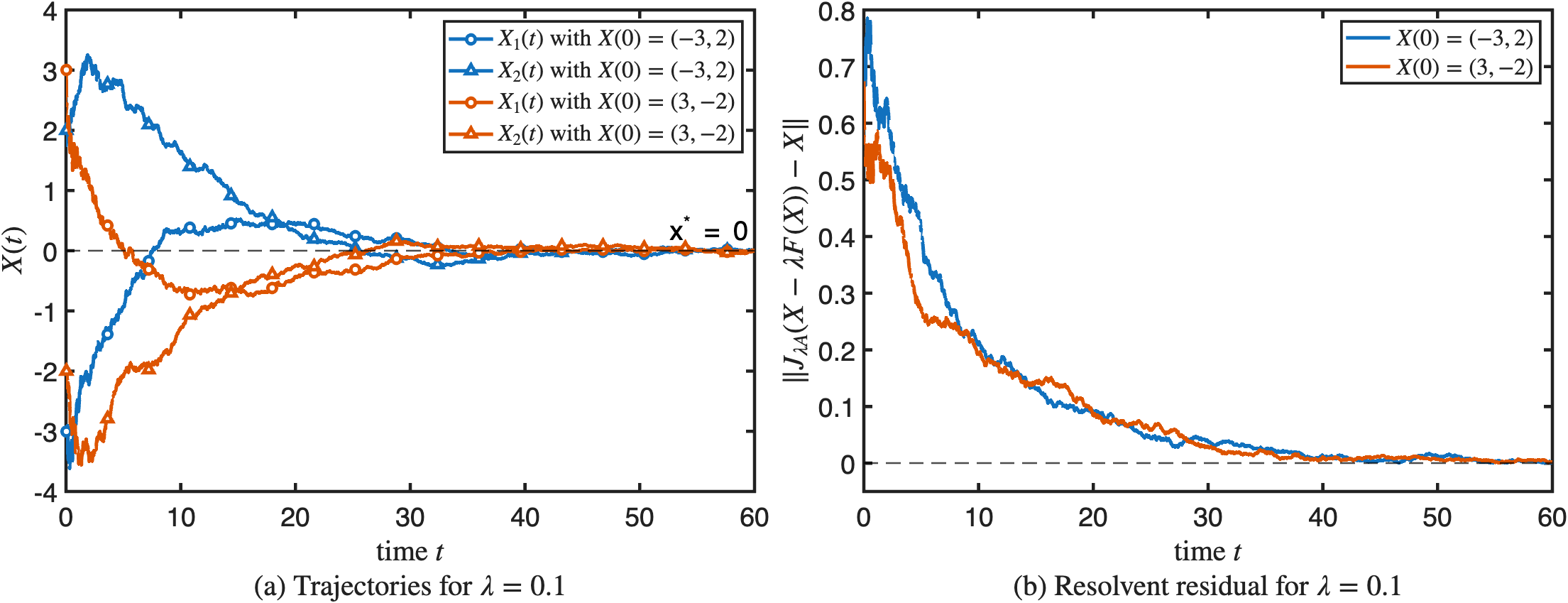}\par\vspace{6pt}
			\includegraphics[width=0.9\textwidth]{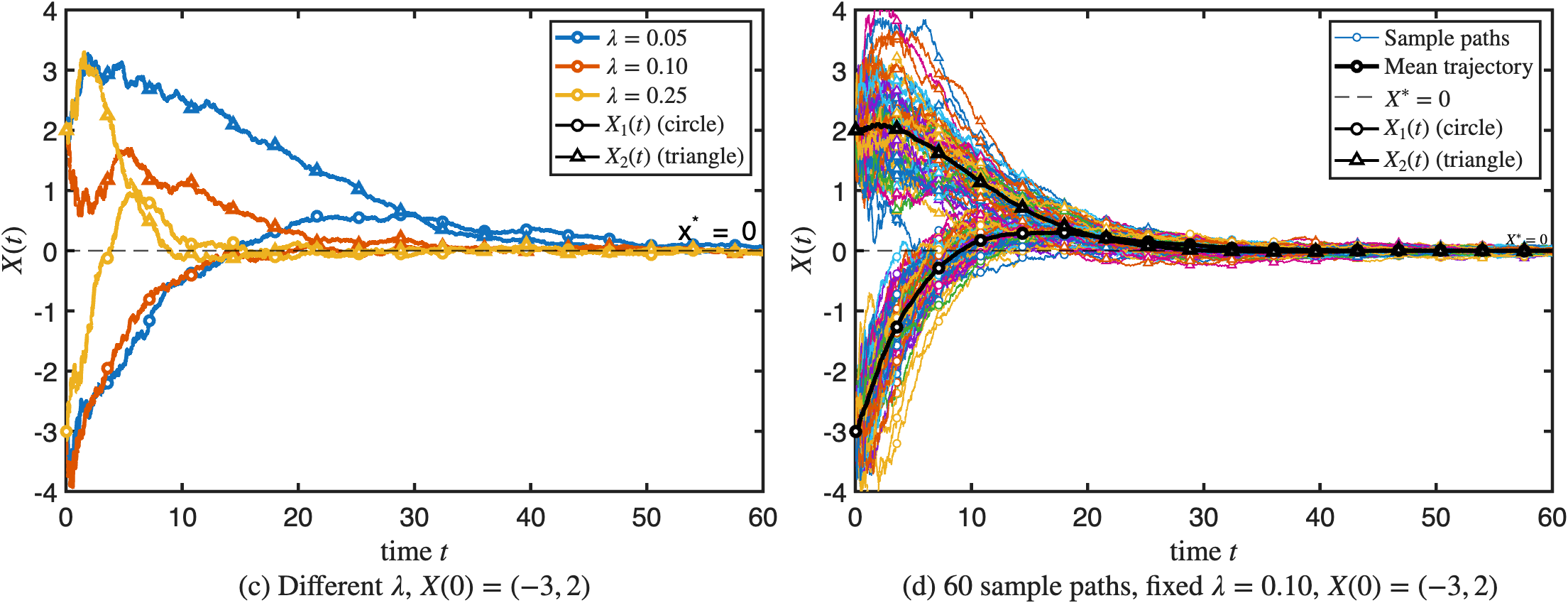}\par\vspace{6pt}
			\caption{Simulation of \eqref{eq:SFBDS} corresponding to Example~\ref{ex:SFBDS} with \(\Phi(t,X(t))=\frac{1}{1+t}I_{2}\).}
			\label{fig:spds-f3}
		\end{figure}

		Now consider the stochastic  dynamica system~\eqref{eq:SFBDS} associated with the monotone inclusion problem~\eqref{eq:MI}, where the operator \(A\) and \(F\) are chosen as in Example~\ref{ex:SFBDS}. By applying Theorem~\ref{thm:AS-conv} with stepsize \(\lambda \in (0,\,1.5279)\), we conclude that the trajectory \(X(t)\) converges almost surely to an \(\mathcal{M}\)-valued random variable \(X^{*}\). In the present setting, the solution set is a singleton, namely \(\mathcal{M}=\{0\}\). Figure~\ref{fig:spds-f3} illustrates the simulated trajectories corresponding to Example~\ref{ex:SFBDS}.

		\vspace{-0.5cm}
		\paragraph{Illustration of Figures~\ref{fig:spds-f3}.} Figure~\ref{fig:spds-f3}(a) displays the evolution of two trajectories, \(X_{1}(t)\) and \(X_{2}(t)\), corresponding to the initial condition \(X(0)=(-3,2)\) (blue), and two trajectories corresponding to the initial condition \(X(0)=(3,-2)\) (red). In all cases, the trajectories converge to the equilibrium point \(x^{*}=(0,0)\). The associated resolvent residual \(\bigl\| X(t) - J_{\lambda A}\bigl(X(t) - \lambda F(X(t))\bigr) \bigr\|\) is observed to decay to zero, confirming convergence of the stochastic dynamics; see Figure~\ref{fig:spds-f3}(b). The simulations are performed with stepsize \(\lambda=0.1\) and diffusion matrix \(\Phi(t,x)=\frac{1}{1+t}I_{2}\).

\noindent

		Figure~\ref{fig:spds-f3}(c) illustrates the evolution of the trajectories of  \eqref{eq:SFBDS} for different values of the stepsize \(\lambda\), with the fixed initial condition \(X(0)=(-3,2)\). The blue trajectories correspond to \(\lambda=0.05\), the red trajectories to \(\lambda=0.10\), and the yellow trajectories to \(\lambda=0.25\). In all cases, convergence to the equilibrium \(x^{*}=0\) is observed; however, smaller values of \(\lambda\) lead to noticeably slower convergence compared with larger admissible stepsizes.
		
		Figure~\ref{fig:spds-f3}(d) displays \(60\) sample paths of the stochastic forward-backward system \eqref{eq:SFBDS} together with their empirical mean trajectory, again starting from the initial condition \(X(0)=(-3,2)\). For each initial condition, the circle and triangle markers represent the first and second components of the state, respectively. All the individual sample paths and their mean converge to the equilibrium \(x^{*}=0\), illustrating the stability of the dynamics and the robustness of the convergence behavior under stochastic perturbations.

\begin{figure}[htbp]
			\centering
			\includegraphics[width=0.9\textwidth]{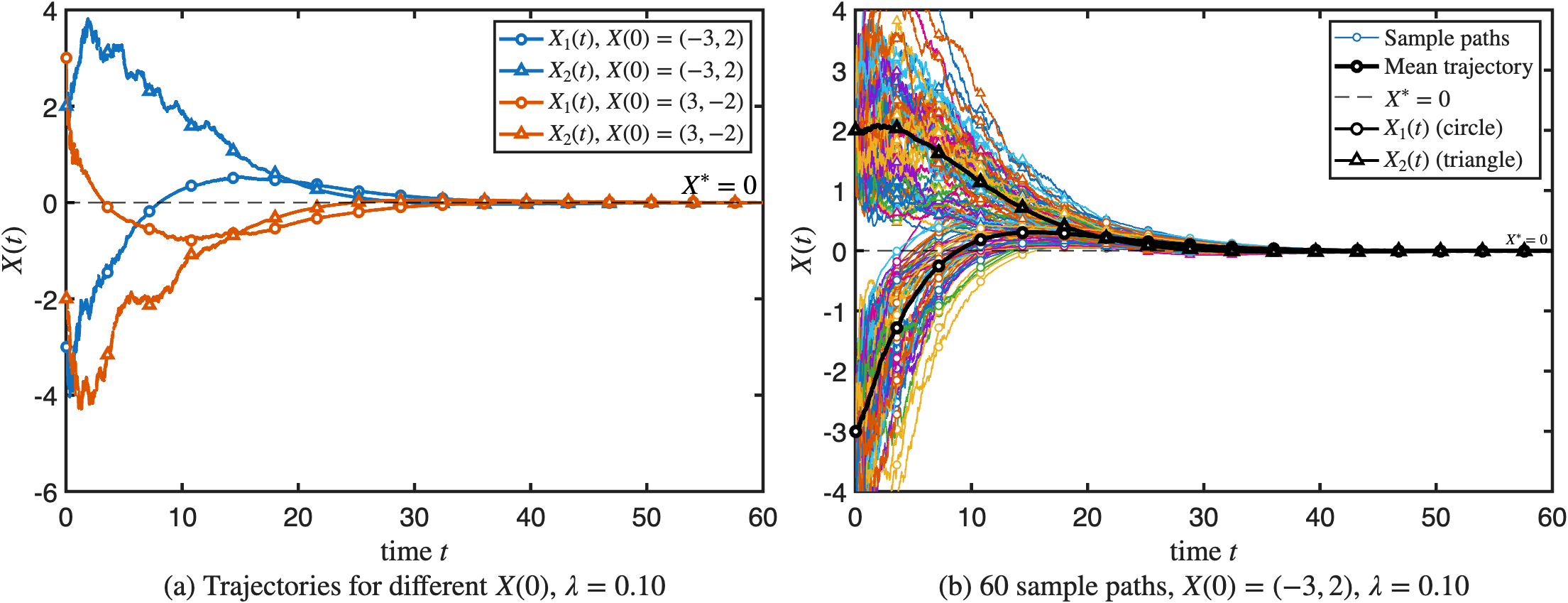}\par\vspace{6pt}
			\caption{Simulation of \eqref{eq:SFBDS} corresponding to Example~\ref{ex:SFBDS} with \(\Phi_2(t,X(t))=\frac{1.5\,(1-e^{-X^{2}(t)})}{1+t}\)}
			\label{fig:spds-f4}
		\end{figure}

		\paragraph{Illustration of Figures~\ref{fig:spds-f4}.}
		Figures~\ref{fig:spds-f4}(a)–(b) illustrate the convergence behavior of the
		stochastic dynamical system~\eqref{eq:SFBDS} for Example~\ref{ex:SFBDS} under a
		time- and state-dependent diffusion coefficient of the form
		\[
		\Phi_2(t,X(t))=\frac{1.5\,(1-e^{-X^{2}(t)})}{1+t}.
		\]
		In Figure~\ref{fig:spds-f4}(a), trajectories corresponding to two different
		initial conditions, \(X(0)=(-3,2)\) (blue) and \(X(0)=(3,-2)\) (red), are shown
		for the same stepsize \(\lambda=0.10\). For each initial condition, the circle
		and triangle markers represent the first and second components of the state,
		respectively. In both cases, the trajectories converge to the equilibrium
		solution \(x^{*}=(0,0)\).
		
		Figure~\ref{fig:spds-f4}(b) presents \(60\) sample paths together with their
		empirical mean trajectory, starting from the initial condition
		\(X(0)=(-3,2)\), with the stepsize fixed at \(\lambda=0.10\). All individual
		sample paths, as well as their mean, are observed to converge toward the
		equilibrium point \(x^{*}=(0,0)\), illustrating the stability of the stochastic
		dynamics under time- and state-dependent noise.

	\begin{example}[Sparse signal recovery]\label{ex:l1-signal}
		We consider a particular instance of the composite optimization problem~\eqref{eq:composite-opt} arising in sparse signal recovery.
        
		Let \(M\in \mathbb R^{m\times n}\) be a nonzero matrix with full column rank, and let \(b\in\mathbb R^{m}\) be a given observation vector. The goal is to recover an unknown signal \(x\in\mathbb R^n\) from the noisy linear model
		\[
		Mx=b+w,
		\]
		where \(w\in\mathbb R^m\) denotes an unknown noise vector.
		A standard \(\ell^1\)-regularized formulation is
		\begin{equation}\label{eq:l1-rls}
			\min_{x\in\mathbb R^n}
			\left\{
			\gamma\|x\|_1+\|Mx-b\|^2
			\right\}, \qquad \gamma>0.
		\end{equation}
			\end{example}
		This is a special case of~\eqref{eq:composite-opt} with
		\[
		h(x)=\|Mx-b\|^2, 
		\qquad 
		g(x)=\gamma\|x\|_1.
		\]
		The corresponding optimality condition is
		\[
		0\in \nabla h(x)+\partial g(x),
		\quad \text{where} \quad
		\nabla h(x)=2M^\top(Mx-b).
		\]
		The associated stochastic proximal gradient dynamical system~\eqref{eq:sproxgds} takes the form
		\begin{equation}\label{eq:sfbds-l1-soft}
			\left\{
			\begin{aligned}
				dX(t)
				&=
				\left[
				\operatorname{prox}_{\lambda\gamma\|\cdot\|_1}
				\bigl(X(t)-2\lambda M^\top(MX(t)-b)\bigr)
				-X(t)
				\right]dt \\
				&\quad
				+\Phi(t,X(t))\,dW(t), \qquad t\ge 0,\\
				X(0)&=X_0 .
			\end{aligned}
			\right.
		\end{equation}
		The proximity operator above corresponds to the soft-thresholding map, acting componentwise as
		\[
		\left(\operatorname{prox}_{\lambda\gamma\|\cdot\|_1}(z)\right)_i
		=
		\begin{cases}
			z_i-\lambda\gamma, & z_i>\lambda\gamma,\\
			0, & |z_i|\le \lambda\gamma,\\
			z_i+\lambda\gamma, & z_i<-\lambda\gamma,
		\end{cases}
		\quad i=1,\ldots,n.
		\]
		
	Since \(M\) has full column rank, the matrix \(M^\top M\) is symmetric positive definite. Consequently, \(h\) is strongly convex and \(\nabla h\) is Lipschitz continuous. It follows that the operator \(\nabla h+\partial g\) is strongly monotone, and the problem admits a unique solution \(x^*\).
	For any stepsize satisfying
\[
0<\lambda<
\frac{2\,\lambda_{\min}(M^\top M)}
{\lambda_{\max}(M^\top M)^2},
\]
and under Assumption~\eqref{ass:H2}, Theorem~\ref{thm:AS-conv} guarantees that the trajectory \(X(t)\) converges almost surely to the unique solution \(x^*\), i.e.,
\[
\lim_{t\to+\infty} X(t)=x^*
\qquad \text{almost surely}.
\]
Moreover, the associated forward-backward residual vanishes asymptotically, namely,
\[
\lim_{t\to+\infty}
\left\|
X(t)-
\operatorname{prox}_{\lambda\gamma\|\cdot\|_1}
\bigl(X(t)-2\lambda M^\top(MX(t)-b)\bigr)
\right\|=0
\qquad \text{almost surely}.
\]

\begin{figure}[htbp]
			\centering
			\includegraphics[width=0.9\textwidth]{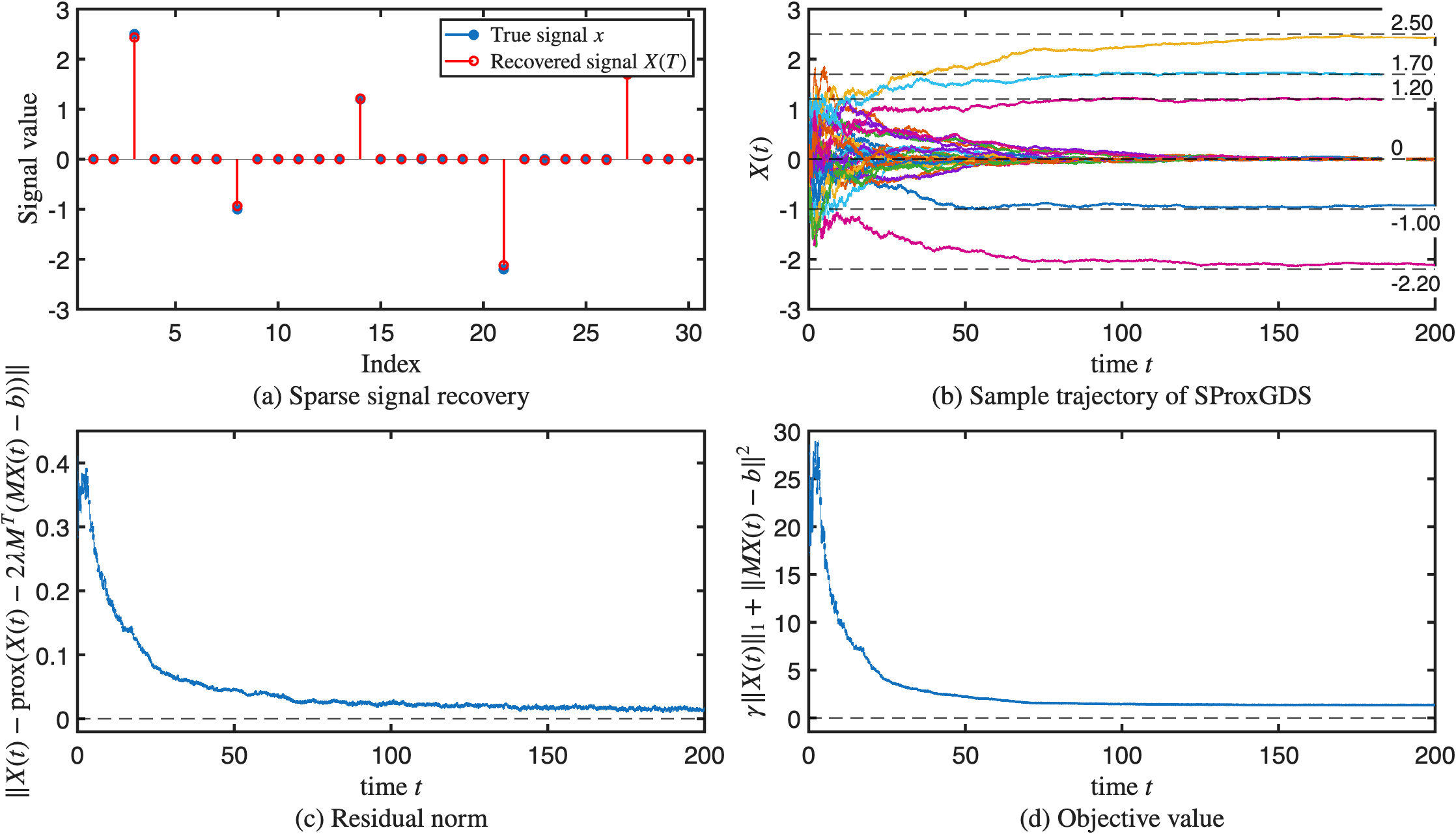}
			\caption{Simulation of \eqref{eq:sfbds-l1-soft} for the sparse signal recovery problem.}
			\label{fig:signal-recovery}
		\end{figure}

	For the numerical illustration, we take \(n=30\) and \(m=70\), and generate \(M\) as a Gaussian random matrix scaled by \(1/\sqrt{m}\), ensuring good conditioning. The true signal \(x\in\mathbb R^n\) is chosen to be sparse, with nonzero components given by
\[
x_3=2.5,\quad x_8=-1.0,\quad x_{14}=1.2,\quad x_{21}=-2.2,\quad x_{27}=1.7,
\]
and all remaining entries equal to zero. The observation vector is generated according to the model \(b=Mx+w\), where the noise vector \(w\in\mathbb R^m\) is sampled from a Gaussian distribution \( \mathcal{N}(0,\sigma^2 I_m) \) with variance \(\sigma=0.03\).
	The system is discretized using the Euler-Maruyama scheme with time step \(\Delta t=10^{-3}\) over the interval \([0,200]\). The diffusion coefficient is chosen as \(\Phi(t,X)=\frac{1}{1+t}I,\)
	which satisfies the vanishing noise condition.

		\paragraph{Illustration of Figure~\ref{fig:signal-recovery}.}
		Figure~\ref{fig:signal-recovery}(a) displays the comparison between the true sparse signal \(x\) and the recovered signal \(X(T)\). It is observed that the stochastic proximal gradient dynamics ~\eqref{eq:sfbds-l1-soft} accurately recover both the support and the amplitudes of the nonzero components of the signal.
		Figure~\ref{fig:signal-recovery}(b) shows the evolution of the components of the trajectory \(X(t)\). Starting from the initial condition \(X(0)=0\), the components exhibit stochastic fluctuations induced by the diffusion term, and gradually settle down, converging to the equilibrium point \(x^{*}\).
		The associated forward-backward residual 
		\[
		\bigl\| X(t)-\operatorname{prox}_{\lambda\gamma\|\cdot\|_1}\bigl(X(t)-2\lambda M^\top(MX(t)-b)\bigr) \bigr\|
		\]
		is observed to decay to zero, confirming convergence of the stochastic dynamics; see Figure~\ref{fig:signal-recovery}(c).
		Finally, Figure~\ref{fig:signal-recovery}(d) illustrates the evolution of the objective function \(\gamma\|X(t)\|_1+\|MX(t)-b\|^2\). The objective decreases rapidly during the initial phase and then stabilizes near its minimum value, indicating convergence of the trajectory toward the optimal solution despite the presence of stochastic perturbations.

\section{Conclusions and Perspectives}\label{sec:conclusion}
Based on our main theoretical results and numerical experiments, we have shown that the
long-term behaviour of the trajectories generated by the proposed stochastic dynamical
systems is stable and converges almost surely to the solutions of the underlying
variational inequality and monotone inclusion problems.
The numerical examples further indicate that the convergence speed of the trajectories
decreases as the stepsize parameter $\lambda$ becomes smaller.
In addition, we have established explicit convergence rates in expectation for both
stochastic dynamical systems, which are consistent with the exponential convergence
behaviour of their deterministic counterparts when the diffusion term vanishes as time
tends to infinity.

We have also demonstrated the applicability of the proposed framework to constrained
optimization problems with strongly pseudoconvex objectives, as well as to composite
optimization problems consisting of a smooth convex term and a possibly nonsmooth convex
term whose sum is strongly convex.
The resulting continuous-time stochastic models provide a natural foundation for the
design of iterative numerical algorithms suitable for practical implementation.
An important direction for future research is the discrete-time Lyapunov analysis of the
associated iterative schemes under monotonicity and pseudomonotonicity assumptions, with
the goal of establishing convergence guarantees and rates comparable to those obtained in
the continuous-time setting.
Finally, although the analysis in this work is presented in a finite-dimensional setting,
the main results extend naturally to infinite-dimensional Hilbert spaces under standard
assumptions; such extensions will be investigated in future work.

		\section*{A \,\, Auxiliary results}
		\renewcommand{\thelemma}{A.\arabic{lemma}}
		\renewcommand{\thetheorem}{A.\arabic{theorem}}
		\renewcommand{\theproposition}{A.\arabic{proposition}}
		\renewcommand{\thedefinition}{A.\arabic{definition}}
		\renewcommand{\thecorollary}{A.\arabic{corollary}}
		\renewcommand{\theremark}{A.\arabic{remark}}
		\renewcommand{\theexample}{A.\arabic{example}}
		
		\setcounter{lemma}{0}
		\setcounter{theorem}{0}
		\setcounter{proposition}{0}
		\setcounter{definition}{0}
		\setcounter{corollary}{0}
		\setcounter{remark}{0}
		\setcounter{example}{0}

		\subsection*{A.1 Deterministic results}
		The following results will be used frequently in Section~\ref{sec:workdone}, and \ref{sec:MI-setting} both for the almost sure convergence analysis and the expectation bounds.

		\begin{theorem}\rm{\cite{kim2016}} \label{thm:VI-unique-Rd}
			Let \(K \subset \mathbb{R}^d\) be a nonempty closed convex set. Suppose \(F : K \to \mathbb{R}^d\) is
			strongly pseudomonotone and weakly continuous on \(K\). Then the variational
			inequality problem \eqref{eq:vi} admits a unique solution.
		\end{theorem}

		\begin{lemma}\rm{(Opial's Lemma, \cite{opial1967})} \label{lem:opial}
			Let \(S\) be a nonempty subset of \(\mathbb{R}^d\), and
			let \(x : [t_0, +\infty) \to \mathbb{R}^d\) with \(t_0 > 0\).
			Assume:
			\begin{enumerate}[label=(\roman*)]
				\item For every \(z \in S\), the limit \(\lim_{t\to\infty} \|x(t) - z\|\) exists.
				\item Every weak sequential cluster point of \(x(t)\) as \(t\to\infty\) belongs to \(S\).
			\end{enumerate}
			Then \(x(t)\) converges weakly to a point in \(S\) as \(t\to\infty\).
		\end{lemma}
		\begin{lemma}\rm{\cite{maulen-soto2024}} \label{lem:2.3.10}
	Let \( f : [0, +\infty) \to \mathbb{R} \) be a real-valued function such that
	\[
	\liminf_{t\to\infty} f(t) \neq \limsup_{t\to\infty} f(t).
	\]
	Then, for any choice of parameters satisfying
	\[
	\liminf_{t\to\infty} f(t) < \alpha < \limsup_{t\to\infty} f(t)
	\quad \text{and} \quad \beta > 0,
	\]
	one can find a sequence \( (t_k)_{k\in\mathbb{N}} \subset [0,\infty) \) such that
	\[
	f(t_k) > \alpha
	\quad \text{and} \quad
	t_{k+1} > t_k + \beta,
	\quad \text{for all } k \in \mathbb{N}.
	\]
\end{lemma}	
\begin{lemma}\rm{[Comparison Lemma, \cite{maulen-soto2024}]\label{lem:comparison}}
	Let \(t_0\ge 0\) and \(T>t_0\).  Assume \(h\in L^1([t_0,T])\), \(\phi\) continuous nondecreasing, and the Cauchy problem
			\[
			\psi'(t)=-\phi(\psi(t))+h(t),\qquad \psi(t_0)=\psi_0>0,
			\]
            has an absolutely continuous solution \(\psi: [t_0, T] \rightarrow [0, +\infty)\).
			If \(\omega\) is a lower semicontinuous, bounded below, and satisfies
			\[
			\omega(t)\le \omega(s)-\int_s^t\phi(\omega(\tau))\,d\tau+\int_s^t h(\tau)\,d\tau,
			\]
            for \(t_o \leq s< t \leq T\) and \(\omega (t_0)=\psi_0\),
			then \(\omega(t)\le\psi(t)\) for all \(t\in[t_0,T]\).
\end{lemma}

\begin{remark}
Lemmas \ref{lem:opial}, \ref{lem:2.3.10}, and \ref{lem:comparison} are used later to establish almost sure convergence and expectation bounds for both classes of stochastic dynamical systems considered in this paper.
\end{remark}

\subsection*{A.2 Stochastic results}
		This subsection provides essential notations and foundational definitions from stochastic analysis, focusing on concepts needed to model optimization dynamics in noisy environments.

		\begin{definition}\rm {(Brownian Motion, \cite{bookoksendal})}
			A \( d \)-dimensional Brownian motion \( W(t) \) is an adapted, continuous stochastic process with independent, stationary Gaussian increments:
			\[
			W(t) - W(s) \sim \mathcal{N}(0, (t - s) I_d), \quad \text{for } 0 \leq s < t.
			\]
		\end{definition}
		
		\begin{definition}\rm  (Stochastic Differential Equation, \cite{bookoksendal}) 
			We consider SDEs of the form:
			\begin{equation} \tag{SDE} \label{eq:sde}
				\mathrm{d}X(t) = b(t, X(t))\, \mathrm{d}t + \sigma(t, X(t))\, \mathrm{d}W(t), \quad X(0) = X_0,
			\end{equation}
			where \( b : [0, +\infty) \times \mathbb{R}^d \to \mathbb{R}^d \) is the drift term, \( \sigma : [0, +\infty) \times \mathbb{R}^d \to \mathbb{R}^{d \times m} \) is the diffusion term, and \( W(t) \) is an \( m \)-dimensional Brownian motion.
		\end{definition}
		\begin{definition} \rm(Itô process, \cite{bookoksendal})
			An \(\mathcal{F}_t\) adapted stochastic process  \(X(t)\) is called Itô process if it satisfies the following form
			\[
			X(t)= X(0) + \int_{0}^{t} b(s, X(s)) \, ds
			+ \int_{0}^{t} \sigma (s, X(s)) \, dW(s),
			\]
			where \(b\) and \(\sigma\) are \(\mathcal{F}_t\)\nobreakdash-adapted processes satisfying the usual integrability conditions.
		\end{definition}
		The following are a few results that will be used to prove our results in the Section~\ref{sec:workdone}
		\begin{proposition} \label{eq:prop238} \rm {\text{(Burkholder–Davis–Gundy inequality\cite{bookMao})}}
			Let \( p > 0 \), \( W \) be an \( m \)-dimensional Brownian motion defined over a filtered probability space 
			\( (\Omega, \mathcal{F}, \{ \mathcal{F}_t \}_{t \geq 0}, \mathbb{P}) \), and let 
			\( g : \Omega \times [0, +\infty) \to \mathbb{R}^m \) (with notation \( g(t) := g(\cdot, t) \)) be such that
			\[
			\mathbb{E} \left[ \int_0^T \| g(s) \|^2 \, ds \right] < +\infty, \quad  \text{for all } t>0,
			\]
			Then, for every \( T > 0 \), there exists a constant \( C_p > 0 \) (depending only on \( p \)) such that
			\[
			\mathbb{E} \left[ \sup_{t \in [0, T]} \left| \int_0^t \langle g(s), dW(s) \rangle \right|^p \right] 
			\leq C_p \, \mathbb{E} \left[ \left( \int_0^T \| g(s) \|^2 \, ds \right)^{p/2} \right].
			\]
		\end{proposition}
		\begin{theorem}\rm {(Mao \cite{bookMao},\, Theorem 1.3.9)}\label{eq:theorem2310}
			Let \( \{A_t\}_{t \geq 0} \) and \( \{U_t\}_{t \geq 0} \) be two continuous adapted increasing processes with \( A_0 = U_0 = 0 \) almost surely. Let \( \{M_t\}_{t \geq 0} \) be a real-valued continuous local martingale with \( M_0 = 0 \) almost surely. Let \( \xi \) be a nonnegative \( \mathcal{F}_0 \)-measurable random variable. Define
			\[
			X_t = \xi + A_t - U_t + M_t, \quad \text{for } t \geq 0.
			\]
			If \( X_t \) is nonnegative and \( \lim_{t \to +\infty} A_t < +\infty \) almost surely, then almost surely
			\[
			\lim_{t \to +\infty} X_t \text{ exists and is finite, and } \lim_{t \to +\infty} U_t < +\infty.
			\]
		\end{theorem}
		\begin{theorem} \rm \cite{bookoksendal} \label{eq:exitencetheorem}
			Let \( b : [0, +\infty) \times \mathbb{R}^d \to \mathbb{R}^d \) and \( \sigma : [0, +\infty) \times \mathbb{R}^d \to \mathbb{R}^{d \times m} \) be measurable functions satisfying the following 
			\[
			\sup_{t \geq 0} \left( \|b(t, 0)\| + \|\sigma(t, 0)\|_{FB} \right) < +\infty,
			\]
			and for every \( T > 0 \), there exists a constant \( C_1 \geq 0 \) such that
			\[
			\|b(t, x) - b(t, y)\| + \|\sigma(t, x) - \sigma(t, y)\|_{FB} \leq C_1 \|x - y\|, \; \text{for all} \, \, x, y \in \mathbb{R}^d, \text{and}  \;t \in [0, T].
			\]
			Then the stochastic differential equation \eqref{eq:sde} has a unique solution \( X \in S_d^q \), where \( S_d^q \) denotes the space of processes with bounded \( q \)-moments.
		\end{theorem}
		\begin{theorem}[Doob \cite{bookdoob}]\label{thm:A3-Doob}
			Let \((M_t)_{t\ge 0}:\Omega\to\mathbb{R}\) be a continuous martingale such that 
			\[
			\sup_{t\ge 0}\mathbb{E}\big(|M_t|^p\big)<+\infty
			\]
			for some \(p>1\). Then there exists a random variable \(M_\infty\in L^p(\Omega;\mathbb{R})\) such that \(\lim_{t\to+\infty}M_t=M_\infty\) almost surely.
		\end{theorem}

		\phantomsection
		\addcontentsline{toc}{section}{\refname}
		
	\end{document}